\documentclass[11pt]{amsart}

\usepackage{amssymb, amscd}
\usepackage{epsfig, mathtools, tensor}
\usepackage[vmargin=1in, hmargin=1.25in]{geometry}
\usepackage[font=small,format=plain,labelfont=bf,up,textfont=it,up]{caption}
\usepackage{microtype}
\usepackage[shortlabels]{enumitem}
\setlist[itemize]{nosep}
\usepackage[backref=page, bookmarks, bookmarksdepth=2, colorlinks=true, linkcolor=blue, citecolor=blue, urlcolor=blue]{hyperref}
\usepackage{etoolbox}
\usepackage{tikz-cd}
\usepackage{tabularray}
\apptocmd{\thebibliography}{\raggedright}{}{}
\usepackage[only,llparenthesis, rrparenthesis, llbracket,rrbracket]{stmaryrd}
\usepackage{refcount}

\mathtoolsset{showonlyrefs}

\newcommand{\Figure}[1]{%
  \par
  \nointerlineskip
  \vspace{5pt}%
  \noindent
  \makebox[\linewidth][c]{%
    \psfig{file=#1,scale=1}%
  }%
  \par
  \nointerlineskip
  \vspace{5pt}%
  \noindent\ignorespaces
}

\makeatletter
\patchcmd{\@maketitle}{\global\topskip42\p@\relax}
  {\global\topskip42\p@\relax \vspace*{-38pt}}
  {}{}
\makeatother

\setenumerate[0]{label=(\alph*)}

\renewcommand*{\backref}[1]{}
\renewcommand*{\backrefalt}[4]{%
    \ifcase #1 (Not cited.)%
    \or        (Cited on page~#2.)%
    \else      (Cited on pages~#2.)%
    \fi}

\DeclareSymbolFont{bbold}{U}{bbold}{m}{n}
\DeclareSymbolFontAlphabet{\mathbbold}{bbold}

\DeclareSymbolFont{extraup}{U}{zavm}{m}{n}
\DeclareMathSymbol{\varheartsuit}{\mathalpha}{extraup}{86}

\newcommand{\arxiv}[1]{\href{http://arxiv.org/abs/#1}{{\tt arXiv:#1}}}
\numberwithin{equation}{section}

\theoremstyle{plain}
\newtheorem{theorem}{Theorem}[section]
\newtheorem{maintheorem}{Theorem}

\newtheorem{lemma}[theorem]{Lemma}

\newtheorem{corollary}[theorem]{Corollary}

\newtheorem*{unnumberedclaim}{Claim}

\newtheorem{casex}{Case}
\newenvironment{case}[1]
 {\renewcommand\thecasex{#1}\casex}
 {\endcasex}

\newtheorem{claimx}{Claim}
\newenvironment{claim}[1]
 {\renewcommand\theclaimx{#1}\claimx}
 {\endclaimx}

\newtheorem{subclaimx}{Subclaim}
\newenvironment{subclaim}[1]
 {\renewcommand\thesubclaimx{#1}\subclaimx}
 {\endsubclaimx}

\providecommand{\previous}{}
\newtheorem*{primedtheoreminner}{Theorem \previous}
\makeatletter
\newenvironment{primedtheorem}[1]{%
  \edef\previous{\getrefnumber{#1}$'$}%
  \let\@currentlabel\previous
  \primedtheoreminner
}{\endprimedtheoreminner}
\makeatother

\providecommand{\previous}{}



\providecommand{\previous}{}



\providecommand{\previous}{}
\newtheorem*{restatetheoreminner}{Theorem \previous}
\makeatletter
\newenvironment{restatetheorem}[1]{%
  \edef\previous{\getrefnumber{#1}}%
  \let\@currentlabel\previous
  \restatetheoreminner
}{\endrestatetheoreminner}
\makeatother

\theoremstyle{definition}
\newtheorem{asm}[theorem]{Assumption}

\newtheorem*{genusasm}{Genus assumption}

\newtheorem{defn}[theorem]{Definition}

\newtheorem{notn}[theorem]{Notation}

\newtheorem{covn}[theorem]{Convention}

\newtheorem{warg}[theorem]{Warning}

\theoremstyle{remark}
\newtheorem{rmk}[theorem]{Remark}
\newenvironment{remark}[1][]{\begin{rmk}[#1] \pushQED{\qed}}{\popQED \end{rmk}}
\newtheorem{eg}[theorem]{Example}
\newenvironment{example}[1][]{\begin{eg}[#1] \pushQED{\qed}}{\popQED \end{eg}}

\theoremstyle{plain}

\newcommand\R{\ensuremath{\mathbb{R}}}

\newcommand\Z{\ensuremath{\mathbb{Z}}}

\DeclareMathOperator{\HH}{H}

\DeclareMathOperator{\Int}{Int}

\newcommand\Span[1]{\ensuremath{\langle #1 \rangle}}

\newcommand\Set[2]{\ensuremath{\left\{\text{#1 $|$ #2}\right\}}}

\newcommand\cC{\ensuremath{\mathcal{C}}}

\newcommand\cZ{\ensuremath{\mathcal{Z}}}

\newcommand\fB{\ensuremath{\mathfrak{B}}}

\newcommand\fE{\ensuremath{\mathfrak{E}}}

\newcommand\fS{\ensuremath{\mathfrak{S}}}

\newcommand\fV{\ensuremath{\mathfrak{V}}}

\newcommand\fh{\ensuremath{\mathfrak{h}}}

\newcommand\bc{\ensuremath{\mathbf{c}}}
\newcommand\bd{\ensuremath{\mathbf{d}}}

\newcommand\bm{\ensuremath{\mathbf{m}}}

\newcommand\bu{\ensuremath{\mathbf{u}}}

\newcommand\bx{\ensuremath{\mathbf{x}}}

\newcommand\bbD{\ensuremath{\mathbb{D}}}

\newcommand\bbS{\ensuremath{\mathbb{S}}}

\newcommand\oZ{\ensuremath{\overline{Z}}}
\newcommand\oZprime{\ensuremath{\overline{Z}\vphantom{Z}'}}

\renewcommand{\oe}{\overline{e}}

\newcommand\otau{\ensuremath{\overline{\tau}}}

\newdimen\CdotAxis
\newcommand*{\CdotAux}[3]{%
  {%
    \settoheight\CdotAxis{$#2\vcenter{}$}%
    \sbox0{%
      \raisebox\CdotAxis{%
        \scalebox{#1}{%
          \raisebox{-\CdotAxis}{%
            $\mathsurround=0pt #2#3$%
          }%
        }%
      }%
    }%
    \dp0=0pt %
    \sbox2{$#2\bullet$}%
    \ifdim\ht2<\ht0 %
      \ht0=\ht2 %
    \fi
    \sbox2{$\mathsurround=0pt #2#3$}%
    \hbox to \wd2{\hss\usebox{0}\hss}%
  }%
}

\newcommand\CH{\ensuremath{\operatorname{\mathcal{CH}}}}

\newcommand\Cycle{\ensuremath{\operatorname{Cycle}}}
\newcommand\CycleUnred{\ensuremath{\operatorname{Cycle}^{\operatorname{ur}}}}
\newcommand\Cell{\ensuremath{\operatorname{Cell}}}
\newcommand\Link{\ensuremath{\operatorname{Link}}}
\newcommand\Arc{\ensuremath{\operatorname{Arc}}}
\newcommand\ArcNosep{\ensuremath{\operatorname{Arc}^{\operatorname{ns}}}}
\newcommand\ArcNosepDist{\ensuremath{\operatorname{Arc}^{\operatorname{ns}}_{\operatorname{dist}}}}
\newcommand\ArcNosepBi{\ensuremath{\operatorname{Arc}^{\operatorname{ns}}_{\operatorname{bi}}}}
\newcommand\Sep{\ensuremath{\operatorname{Sep}}}
\newcommand\SepUnb{\ensuremath{\operatorname{Sep}_{\operatorname{unb}}}}
\newcommand\supp{\ensuremath{\operatorname{supp}}}
\newcommand\black{\ensuremath{\operatorname{black}}}
\newcommand\purple{\ensuremath{\operatorname{purple}}}

\title{The complex of homologous curves is \texorpdfstring{$1$}{1}-connected}

\author{Andrew Putman}
\address{Department of Mathematics; University of Notre Dame; 255 Hurley Hall; Notre Dame, IN 46556; USA}
\email{andyp@nd.edu}

\thanks{AP was supported by NSF grant DMS-2305183.}

\begin{document}
    
\newpage
        
\begin{abstract}
The complex of homologous curves on a genus-$g$ surface is the subcomplex of the
curve complex consisting of curves in a fixed primitive homology class.  It
plays an important role in recent work on the homology of the Torelli group.
We prove that it is $1$-connected for $g \geq 4$.
\end{abstract} 

\maketitle
\thispagestyle{empty}

\vspace{-20pt}
\section{Introduction}
\label{section:introduction}

Let $\Sigma_g$ be a closed oriented genus-$g$ surface.  A simple closed curve on $\Sigma_{g}$ is essential if
it does not bound a disk.  We will not distinguish between a simple closed curve and its isotopy class.
The curve complex $\cC_g$ of $\Sigma_{g}$ is the simplicial complex whose $p$-simplices
are sets $\{\gamma_0,\ldots,\gamma_p\}$ of distinct essential simple closed curves on $\Sigma_g$
that can be realized disjointly.
The curve complex was introduced by Harvey \cite{HarveyCurve}.  Harer \cite{HarerStability, HarerVCD}
proved that it is $(2g-3)$-connected.  In this paper, we study the connectivity of
the subcomplex of the curve complex consisting of curves in a fixed primitive homology class.

\subsection{Complex of homologous curves}

Fix some $v \in \HH_1(\Sigma_g) \cong \Z^{2g}$ that is primitive, i.e., such that $v$ is not divisible
by any $d \geq 2$.  Let $\CH_v$ be the full subcomplex of $\cC_g$ spanned by
the vertices $\gamma$ that can be oriented such that $[\gamma] = v$.
Whenever we talk about vertices of $\CH_v$, we will orient them in this way.
The following figures show what a $1$-simplex and a $2$-simplex in $\CH_v$ look like.  In them,
$v$ is unspecified but equals the common homology class of the oriented curves on the surface.
\Figure{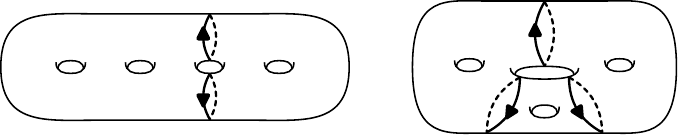}
The space $\CH_v$ is called the {\em complex of homologous curves}.  It
was introduced by Putman \cite{PutmanTrick}, who proved that it
is connected for $g \geq 3$.  Hatcher--Margalit \cite{HatcherMargalit} gave an alternate proof of this.
The space $\CH_v$ plays an important role in recent work of Minahan \cite{MinahanThesis},
Minahan--Putman \cite{MinahanPutmanH2}, and Gaifullin \cite{GaifullinBig} on the homology groups
of the Torelli group.

\subsection{Simple connectivity}

Our main result is that $\CH_v$ is simply connected for $g \geq 4$:

\begin{maintheorem}
\label{maintheorem:pi1}
Fix $g \geq 4$.  Let $v \in \HH_1(\Sigma_g)$ be primitive.  Then $\CH_v$ is simply connected.
\end{maintheorem}

In \cite{MinahanAcyclic}, Minahan claims to prove that $\CH_v$ is $(g-3)$-acyclic, i.e., that
its reduced integral homology vanishes up to degree $g-3$.  This result is used in all the aforementioned work
on the homology of the Torelli group.  If it holds, then Theorem \ref{maintheorem:pi1} will imply
that $\CH_v$ is $(g-3)$-connected.  

Unfortunately, there are errors in \cite{MinahanAcyclic}.  The most
important appears on page 29 of \cite{MinahanAcyclic}, in the proof of its Theorem A.  In that proof,
the descending link does not always have the claimed connectivity;\footnote{As 
justification, Minahan cites his Lemma 6.1, which he applies to each
component $\Sigma_i$ of a disconnected surface.
Using his notation, that lemma has
the hypothesis $|\fB_+(\Sigma_i)|,|\fB_-(\Sigma_i)| \geq 2$.  However, in the bad descending
link one component $\Sigma_i$ has $|\fB_+(\Sigma_i)| = |\fB_-(\Sigma_i)| = 1$.}
indeed, it can be a disconnected discrete set.
Minahan has informed the author that he can fix this.  In any case, Theorem \ref{maintheorem:pi1} 
suffices for our work with Minahan in \cite{MinahanPutmanH2} on the second rational cohomology of the
Torelli group.

\begin{remark}
We encounter the same difficulty with descending links in our proof in \S \ref{section:horizontaledges} below, which
deals with ``horizontal edges''.  Our solution to it seems special to proving simple connectivity, and
we do not know how to generalize it to higher dimensions.  After this paper was written, we learned that 
Gaifullin \cite{GaifullinMinahan} has independently proved that $\CH_v$ is $(g-3)$-connected.
As Gaifullin emphasizes in his paper, his proof can be viewed
as a correction and simplification of Minahan's approach.
\end{remark}

\begin{remark}
See \S \ref{section:ai} for more information on the history of our paper.
\end{remark}

\subsection{Cycle complex}

Our proof of Theorem \ref{maintheorem:pi1} is inspired by Hatcher--Margalit's proof in \cite{HatcherMargalit}
that $\CH_v$ is connected for $g \geq 3$.  They embed $\CH_v$ into a larger complex
$\Cycle_v$ called the {\em cycle complex}.  The cycle complex was introduced by Bestvina--Bux--Margalit \cite{BBMTorelli}
in their work on the cohomological dimension of the Torelli group.  Its points parameterize ways of writing
$v \in \HH_1(\Sigma_g)$ as a positive real linear combination of disjoint oriented curves (subject to a reducedness
condition we will discuss in \S \ref{section:cyclecomplex}).

\subsection{Informal discussion of cycle complex} 

We will define
$\Cycle_v$ formally in \S \ref{section:cyclecomplex} below, so in this introduction we will just try to give
the flavor of the definition via some examples.  Let $\gamma_1,\ldots,\gamma_4$ be the following curves on $\Sigma_2$:
\Figure{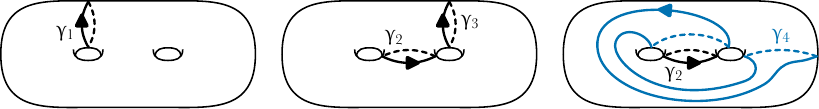}
We have 
\[[\gamma_1] = [\gamma_2] + [\gamma_3] = 2[\gamma_2] + [\gamma_4].\]
Setting $v = [\gamma_1]$, we then have three points of $\Cycle_v$:
\[\gamma_1 \quad \text{and} \quad \gamma_2 + \gamma_3 \quad \text{and} \quad 2 \gamma_2 + \gamma_4.\]
You move around in $\Cycle_v$ by varying the coefficients of the curves while keeping
the homology class fixed.  If the coefficient of a curve goes to $0$, the curve disappears.
For instance, in the above figure we have paths
\begin{align*}
t \mapsto &(1-t) \gamma_1 + t \gamma_2 + t \gamma_3, \\
t \mapsto &(1+t) \gamma_2 + (1-t) \gamma_3 + t \gamma_4,
\end{align*}
where $t$ ranges over the interval $[0,1]$.  These paths go from $\gamma_1$ to $\gamma_2 + \gamma_3$
and from $\gamma_2 +\gamma_3$ to $2\gamma_2 +\gamma_4$.  However, the map 
\[t \mapsto (1-t) \gamma_1 + 2t \gamma_2 + t \gamma_4\]
is {\em not} a path from $\gamma_1$ to $2\gamma_2 + \gamma_4$ since $\gamma_4$ intersects $\gamma_1$.

\subsection{Height function}

Bestvina--Bux--Margalit \cite{BBMTorelli} proved that $\Cycle_v$ is contractible.  Alternate
expositions of this proof can be found in \cite{HatcherMargalit} and \cite{PutmanCycle}.  The complex
$\CH_v$ is a subspace of $\Cycle_v$ as follows:
\begin{itemize}
\item A $p$-simplex $\{\gamma_0,\ldots,\gamma_p\}$ of $\CH_v$ is identified with the following subspace
of $\Cycle_v$:
\[\Set{$t_0 \gamma_0 + \cdots + t_p \gamma_p$}{$t_0,\ldots,t_p \geq 0$,\ $t_0 + \cdots + t_p = 1$} \subset \Cycle_v.\]
\end{itemize}
It is natural to try to use the contractibility
of $\Cycle_v$ to study the topology of $\CH_v$.  To this end, define a map
$\fh\colon \Cycle_v \rightarrow \R$ as follows.  A point of $\Cycle_v$ can
be written as $c_1 \gamma_1 + \cdots + c_k \gamma_k$ with the $\gamma_i$ disjoint oriented simple closed
curves and $c_1,\ldots,c_k \geq 0$.  We then set
\[\fh(c_1 \gamma_1 + \cdots + c_k \gamma_k) = c_1 + \cdots + c_k \in \R.\]
The letter $\fh$ stands for ``height''. 
The function $\fh$ restricts to $1$ on the subspace $\CH_v$, and Hatcher--Margalit \cite{HatcherMargalit}
proved that $\fh \geq 1$ and $\CH_v = \fh^{-1}(1)$.  

As in their work, the basic strategy of our proof is
to view $\fh$ as a sort of ``Morse function''.  Start with a loop $\ell$ in $\CH_v$.  Our goal is to show
that $\ell$ bounds a disk in $\CH_v$.  The loop $\ell$
bounds a disk $D$ in the contractible space $\Cycle_v$.  We push $D$ down a little bit at
a time until it lies in $\fh^{-1}(1) = \CH_v$.  This requires doing two things:
\begin{itemize}
\item Understanding links in $\Cycle_v$ and how they interact with $\fh$.  We will not be able to
understand the topology of the links entirely, but we will achieve enough understanding to prove $1$-connectivity.
\item Dealing with horizontal cells, that is, with cells of $\Cycle_v$ on which $\fh$ is constant.
This leads to genuine difficulties, and those difficulties are the main reason we are unable to prove
higher connectivity.
\end{itemize}

\begin{remark}
This kind of Morse theory on polyhedral complexes was pioneered by Bestvina--Brady \cite{BestvinaBrady},
whose terminology and point of view strongly influenced our thinking on this.
\end{remark}

\subsection{Outline}

We start with two sections of preliminaries: \S \ref{section:arcs} discusses various
complexes of arcs, and \S \ref{section:sep} discusses various complexes of separating curves.
We start the main part of the paper
in \S \ref{section:cyclecomplex} by defining the cycle complex and discussing its
basic properties.  We then introduce the height function in \S \ref{section:morse}.
In \S \ref{section:sublevel}, we reduce Theorem \ref{maintheorem:pi1} to a variant we call
Theorem \ref{maintheorem:disk}.
In \S \ref{section:horizontal2cells}, \S \ref{section:horizontaledges}, and
\S \ref{section:vertices} we describe three moves on disks mapping into the cycle complex.  We use
these moves to prove Theorem \ref{maintheorem:disk} in \S \ref{section:mainproof}.  We close
with our AI declaration in \S \ref{section:ai}, which also discusses the history of this paper. 

\section{Preliminaries: complexes of arcs}
\label{section:arcs}

We start with some preliminary results about complexes of arcs on a surface.
These results will only be used for the proofs of our results about the complex
of separating curves in \S \ref{section:sep} below, and a first-time reader
might want to skip this section (cf.\ Remark \ref{remark:skipsep} below).
Let $S$ be a compact connected oriented surface with nonempty boundary.

\subsection{Arc complex}

Let $\Delta \subset \partial S$ be a finite nonempty set.  An {\em arc based at $\Delta$} is an
arc $\alpha$ in $S$ with the following properties:
\begin{itemize}
\item the interior of $\alpha$ is embedded in the interior of $S$; and
\item the endpoints $x$ and $y$ of $\alpha$ lie in $\Delta$.  We allow $x = y$, and say that
$\alpha$ connects $x$ and $y$.  Arcs are not oriented, so $x$ and $y$ are not ordered.
\end{itemize}
We will always consider arcs up to isotopies fixing their endpoints.
The arc $\alpha$ is {\em essential} if it is
not homotopic fixing its endpoints to a constant map or to a path in $\partial S$ whose
interior contains no points of $\Delta$.
The {\em arc complex} based at $\Delta$, denoted $\Arc(S,\Delta)$, is the simplicial complex
whose $p$-simplices are collections $\{\alpha_0,\ldots,\alpha_p\}$ of distinct essential arcs
based at $\Delta$ that can be realized such that their interiors are pairwise disjoint.  The arcs
in a simplex can share endpoints.  The following is an example of a $4$-simplex in this complex:
\Figure{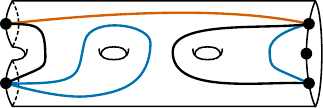}
The complex $\Arc(S,\Delta)$ was introduced by Harer,
who proved in \cite[Theorem 1.5]{HarerStability} and \cite[Theorem 1.1]{HarerVCD} that $\Arc(S,\Delta)$ is contractible except
when $S$ is a disk or an annulus and all points of $\Delta$ lie in one component of $\partial S$.
See \cite{HatcherFlow} for an easier proof of Harer's
results on $\Arc(S,\Delta)$.  A version of this
easier proof can also be found in the survey \cite[Theorem 4.1]{WahlSurvey}.

\subsection{Subcomplexes: nonseparation and distinct endpoints}

Continue to let $\Delta \subset \partial S$ be a nonempty finite set.  Assume that $|\Delta| \geq 2$.
The {\em nonseparating arc complex with distinct endpoints} based
at $\Delta$, denoted $\ArcNosepDist(S,\Delta)$, is the subcomplex of $\Arc(S,\Delta)$ consisting of simplices
$\{\alpha_0,\ldots,\alpha_p\}$ with the following two properties:
\begin{itemize}
\item[(i)] The union $\alpha_0 \cup \cdots \cup \alpha_p$ of the arcs does not separate $S$.  Note that this is stronger
than merely requiring the individual arcs to be nonseparating.
\item[(ii)] Each $\alpha_i$ connects two different points of $\Delta$.
\end{itemize}
Letting $h$ be the genus of $S$ and $r$ be the number of components of $\partial S$ containing a point
of $\Delta$, our main result in this section is that $\ArcNosepDist(S,\Delta)$ is $(2h+r-3)$-connected.  See Theorem \ref{theorem:arcnosepdist} below.

\begin{remark}
A variant of this is the nonseparating arc complex $\ArcNosep(S,\Delta)$ consisting of simplices satisfying (i) but not necessarily
(ii).  This complex is also $(2h+r-3)$-connected, but since we will not need this we omit the proof.
\end{remark}

\subsection{Bipartite nonseparating arc complex}

Our proof that $\ArcNosepDist(S,\Delta)$ is highly connected uses yet another complex of arcs.  Let $\Delta_1$ and
$\Delta_2$ be two disjoint nonempty finite subsets of $\partial S$.  The {\em nonseparating bipartite arc complex} based
at $\Delta_1 \sqcup \Delta_2$, denoted $\ArcNosepBi(S,\Delta_1,\Delta_2)$, is the subcomplex of $\Arc(S,\Delta_1 \sqcup \Delta_2)$ consisting of simplices
$\{\alpha_0,\ldots,\alpha_p\}$ with the following two properties:
\begin{itemize}
\item[(i)] The union $\alpha_0 \cup \cdots \cup \alpha_p$ of the arcs does not separate $S$.  Note that this is stronger
than merely requiring the individual arcs to be nonseparating.
\item[(ii)] Each $\alpha_i$ connects a point of $\Delta_1$ and a point of $\Delta_2$.
\end{itemize}
The complex $\ArcNosepBi(S,\Delta_1,\Delta_2)$ was introduced by Harer.  He proved the following theorem:

\begin{theorem}[{Harer, \cite[Theorem 1.4]{HarerStability}}]
\label{theorem:bipartitearc}
Let $S$ be a compact connected oriented surface with boundary.  Let $\Delta_1$ and $\Delta_2$ be two
disjoint nonempty finite subsets of $\partial S$.  Let $h$ be the genus of $S$ and let $r$ be
the number of components of $\partial S$ containing a point of $\Delta_1 \sqcup \Delta_2$.  Then
$\ArcNosepBi(S,\Delta_1,\Delta_2)$ is $(2h+r-3)$-connected.
\end{theorem}

\begin{remark}
The paper \cite{WahlNonorientable} corrects an error in Harer's proof of Theorem \ref{theorem:bipartitearc}; see
\cite[Theorems 2.3 \& 3.2]{WahlNonorientable}.  An expository account of all of this can be
found in \cite{WahlSurvey}.  Theorem \ref{theorem:bipartitearc} appears there as \cite[Theorem 4.8]{WahlSurvey}.
\end{remark}

\subsection{Link arguments}

Our proof that $\ArcNosepDist(S,\Delta)$ is highly connected will use a standard technique
called a link argument.  For a simplicial complex $X$ and a simplex $\sigma$ of $X$, recall
that the link of $\sigma$, denoted $\Link(\sigma)$, is the subcomplex of $X$ consisting
of all simplices $\tau$ of $X$ that are disjoint from $\sigma$ but for which $\sigma \cup \tau$
is a simplex.  Here we are regarding simplices of a simplicial complex as sets of vertices.
Hatcher--Vogtmann formalized link arguments as follows:\footnote{We give a special case of their
result that is sufficient for our applications.}

\begin{lemma}[{Hatcher--Vogtmann, \cite[Proposition 2.1]{HatcherVogtmannTethers}}]
\label{lemma:linkargument}
Let $X$ be a simplicial complex and let $Y$ be a full\footnote{Here ``full'' means that a simplex of $X$ lies
in $Y$ if and only if all of its vertices lie in $Y$.} subcomplex of $X$.  For some $n \geq 0$, assume
that the following holds:
\begin{itemize}
\item Let $\sigma$ be a $p$-simplex of $X$ such that no vertices of $\sigma$ lie in $Y$.  Then
$\Link(\sigma) \cap Y$ is $(n-p-1)$-connected.
\end{itemize}
Then $\pi_i(X,Y) = 0$ for all $i \leq n$.
\end{lemma}

\begin{remark}
Our convention is that a space $Z$ is $d$-connected if for all $k \leq d$, all maps
$\bbS^k \rightarrow Z$ extend to $\bbD^{k+1}$.  Since $\bbS^n=\bbD^n = \emptyset$ for
$n \leq -1$, this means in particular that all spaces are $d$-connected
for $d \leq -2$ and a space is $(-1)$-connected if and only if it is nonempty.
\end{remark}

\subsection{Connectivity of the nonseparating arc complex with distinct endpoints}

We now prove the main result of this section:

\begin{theorem}
\label{theorem:arcnosepdist}
Let $S$ be a compact connected oriented surface with boundary.  Let $\Delta$ be a finite
subset of $\partial S$ with $|\Delta| \geq 2$.  Let $h$ be the genus of $S$ and let $r$ be
the number of components of $\partial S$ containing a point of $\Delta$.  Then
$\ArcNosepDist(S,\Delta)$ is $(2h+r-3)$-connected.
\end{theorem}
\begin{proof}
This is trivial if $2h+r-3 \leq -2$ and easy if $2h+r-3 = -1$, so we can assume that $2h+r-3 \geq 0$.
Pick a point $x_0 \in \Delta$.  Set $\Delta_1 = \{x_0\}$ and $\Delta_2 = \Delta \setminus \{x_0\}$.
The complex $\ArcNosepBi(S,\Delta_1,\Delta_2)$ is a full
subcomplex of $\ArcNosepDist(S,\Delta)$.  Theorem \ref{theorem:bipartitearc}
says that $\ArcNosepBi(S,\Delta_1,\Delta_2)$ is $(2h+r-3)$-connected, so it is enough to show
that $\pi_i(\ArcNosepDist(S,\Delta),\ArcNosepBi(S,\Delta_1,\Delta_2)) = 0$ for $i \leq 2h+r-3$.  

We will do this via a link argument using Lemma \ref{lemma:linkargument}.  Let
$\sigma = \{\alpha_0,\ldots,\alpha_p\}$ be a $p$-simplex of $\ArcNosepDist(S,\Delta)$ such that
no $\alpha_i$ are vertices of $\ArcNosepBi(S,\Delta_1,\Delta_2)$.  Equivalently, each $\alpha_i$
connects two distinct points of $\Delta_2$.  Let $L_{\sigma}$ be the intersection of 
$\Link(\sigma)$ with $\ArcNosepBi(S,\Delta_1,\Delta_2)$.  We must prove that
$L_{\sigma}$ is 
\[(2h+r-3)-p-1 = 2h+r-p-4\]
connected.

Let $T$ be the connected surface obtained by cutting $S$ open along the $\alpha_i$.
Let $\Delta'_1$ and $\Delta'_2$ be the full preimages of $\Delta_1$ and $\Delta_2$
under the regluing map $T \rightarrow S$.  When forming $\Delta'_2$ from
$\Delta_2$, the points in $\Delta_2$ that are endpoints of the $\alpha_i$ split
into several points, one for each ``corner'' formed by $\alpha_0 \cup \cdots \cup \alpha_p$
at a point of $\Delta_2$:
\Figure{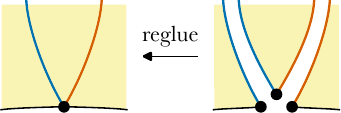}
Since none of the $\alpha_i$ ends at $x_0$, the point $x_0$ forming $\Delta_1$ does
not split and $\Delta'_1$ is a single point.  We have an isomorphism
between $L_{\sigma}$ and $\ArcNosepBi(T,\Delta'_1,\Delta'_2)$.  Our goal, therefore,
is to prove that $\ArcNosepBi(T,\Delta'_1,\Delta'_2)$ is $(2h+r-p-4)$-connected.

Let $h'$ be the genus of $T$ and let $r'$ be the number of boundary components of $T$ that
contain a point of $\Delta'_1 \sqcup \Delta'_2$.  Theorem \ref{theorem:bipartitearc}
says that $\ArcNosepBi(T,\Delta'_1,\Delta'_2)$ is $(2h'+r'-3)$-connected.  It follows
that it is enough to prove that $2h+r-p-4 = 2h'+r'-3$, i.e., that 
\[2h+r = 2h'+r'+p+1.\]  
Let $s$ be the number of boundary components of $S$ that do 
not contain a point of $\Delta_1 \sqcup \Delta_2$.  The surface $S$ has $r+s$ boundary components, and
the surface $T$ has $r'+s$ boundary components.  We therefore have
\begin{align*}
\chi(S) &= 2-2h-r-s,\\
\chi(T) &= 2-2h'-r'-s.
\end{align*}
Cutting open a surface along a single arc connecting two points of its boundary increases its Euler
characteristic by $1$, so $\chi(T) = \chi(S) + (p+1)$.  Plugging this into the above formulas,
we get
\[2-2h'-r'-s = 2-2h-r-s+(p+1).\]
Rearranging this, we get $2h+r=2h'+r'+p+1$,
as desired.
\end{proof}

\section{Preliminaries: complexes of separating curves}
\label{section:sep}

We next prove some preliminary results about complexes of separating curves on a surface.
Let $S$ be a compact connected oriented surface, possibly with boundary.  A simple closed curve
on $S$ is essential if it is not homotopic to a point or a boundary component.

\subsection{Separating curves}

Let $\Sep(S)$ be the full subcomplex of the curve complex of $S$ whose vertices are
isotopy classes of essential simple closed separating curves.  This 
was first studied by Farb--Ivanov, who proved in \cite[Theorem 4]{FarbIvanov} 
that $\Sep(\Sigma_g)$ is connected for $g \geq 3$.  Putman \cite{PutmanTrick} 
gave a different proof of this and also proved that $\Sep(\Sigma_g)$ is $1$-connected
for $g \geq 4$.  Finally, Looijenga \cite{LooijengaSep} proved higher connectivity and
extended this all to surfaces with boundary.  It follows from his results
that $\Sep(S)$ is $(h-3)$-connected
if $S$ is a compact connected oriented genus-$h$ surface, possibly with boundary.

\subsection{Highly unbalanced curves}

Assume that $S$ has $2b$ boundary components divided into $b$ black components and $b$ purple components.
In our pictures, we will try to draw these components on opposite sides of the surface.  For
instance:
\Figure{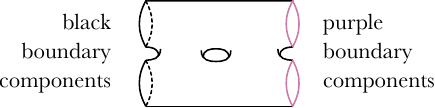}
As in this figure, we will assume throughout this section that $b \geq 2$.  A {\em highly unbalanced curve} on $S$
is a simple closed essential separating curve $\gamma$ satisfying the following condition:
\begin{itemize}
\item The subsurface on one side of $\gamma$ has at least $2$ more boundary components of
one color than the other. 
\end{itemize}
Since there are equal numbers of black and purple boundary components, the above condition
holds for the subsurface on one side of $\gamma$ if and only if it holds for the subsurface
on the other side.  Here are three examples of highly unbalanced curves:
\Figure{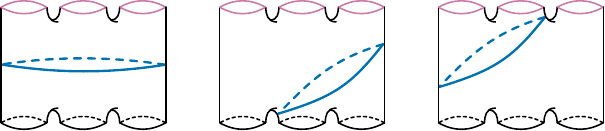}
The {\em highly unbalanced} curve complex, denoted $\SepUnb(S)$, is 
the full subcomplex of the curve complex spanned by the highly unbalanced curves.

\begin{remark}
\label{remark:skipsep}
The above definition might seem a bit unmotivated, but it turns out to be exactly what
we need for our work on the complex of homologous curves.  A first-time reader might
want to just read the statements of our theorems below, omitting their proofs and
then reading the rest of the paper.
\end{remark}

\subsection{Connectedness of the highly unbalanced curve complex}

What conditions are needed for $\SepUnb(S)$ to be connected?  Our assumptions imply
that it has infinitely many vertices, so one obvious necessary condition is that
it must have at least one edge.
A bit of reflection shows that this leads to the following condition:

\begin{lemma}
\label{lemma:sepunbconnected}
For some $h \geq 0$ and $b \geq 2$, 
let $S$ be a compact connected oriented genus-$h$ surface with $2b$ boundary components, divided
into $b$ black and $b$ purple boundary components.  Assume that $h+b \geq 3$.
Then $\SepUnb(S)$ is connected.
\end{lemma}
\begin{proof}
Let $\Delta$ be a set consisting of exactly one point in each black boundary component
of $S$.  When we talk about arcs connecting black boundary components, we mean 
arcs connecting points of $\Delta$.
Theorem \ref{theorem:arcnosepdist} says that $\ArcNosepDist(S,\Delta)$ is
$(2h+b-3)$-connected.  Since $h+b \geq 3$, this
implies that $\ArcNosepDist(S,\Delta)$ is connected.  We will 
construct a map $\phi$ from the vertices of $\ArcNosepDist(S,\Delta)$
to the vertices of $\SepUnb(S)$ satisfying the following two properties:
\begin{itemize}
\item[1.] If $\{\alpha_0, \alpha_1\}$ is an edge of $\ArcNosepDist(S,\Delta)$,
then there is a path in $\SepUnb(S)$ from $\phi(\alpha_0)$ to $\phi(\alpha_1)$.
\item[2.] Each vertex of $\SepUnb(S)$ is connected by a path in $\SepUnb(S)$ to $\phi(\beta)$ for some
vertex $\beta$ of $\ArcNosepDist(S,\Delta)$.
\end{itemize}
Since $\ArcNosepDist(S,\Delta)$ is connected, these two facts will imply that
$\SepUnb(S)$ is connected.

For a vertex $\alpha$ of $\ArcNosepDist(S,\Delta)$, let
$\phi(\alpha)$ be the following simple closed curve:
\begin{itemize}
\item Assume that $\alpha$ connects the black boundary component $\partial$ to the black
boundary component $\partial'$.  Then $\phi(\alpha)$ is the boundary component
of a regular neighborhood of $\alpha \cup \partial \cup \partial'$ that lies in the interior
of $S$.
\end{itemize}
The curve $\phi(\alpha)$ is highly unbalanced, and thus forms a vertex of $\SepUnb(S)$:
\Figure{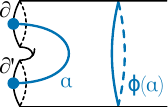}
Consider an edge $\{\alpha_0, \alpha_1\}$ of $\ArcNosepDist(S,\Delta)$.  Since
$\alpha_0 \cup \alpha_1$ does not separate $S$, we can find a simple closed separating curve
$\gamma$ in $S$ that is disjoint from $\alpha_0 \cup \alpha_1$ and bounds on one side
all the purple boundary components and none of the black boundary components:
\Figure{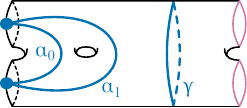}
The curve $\gamma$ is highly unbalanced, so after possibly deleting repeated
vertices the vertices $\phi(\alpha_0),\gamma,\phi(\alpha_1)$ form an edge path
in $\SepUnb(S)$.  Item 1 above follows.

Now consider a vertex $\delta$ of $\SepUnb(S)$.  Since $\delta$ is highly unbalanced, it
must bound a subsurface $T$ containing at least $2$ black boundary components $\partial$
and $\partial'$.  Letting $\beta$ be an arc in $T$ connecting $\partial$ to $\partial'$,
the arc $\beta$ is a vertex of $\ArcNosepDist(S,\Delta)$ such that 
$\phi(\beta)$ is either disjoint from or equal to $\delta$:
\Figure{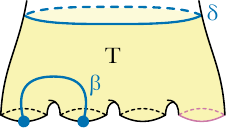}
In either case, $\delta$ is connected by a path in $\SepUnb(S)$ to $\phi(\beta)$, as in item 2
above.
\end{proof}

\subsection{Connectedness of the highly unbalanced curve complex, II}
\label{section:unbalanced2}

We will soon turn to proving that $\SepUnb(S)$ is simply connected for appropriate
$S$.  First, however, we need a variant of Lemma \ref{lemma:sepunbconnected}.
For a subsurface $S'$ of $S$, let $\SepUnb(S,S')$ be the full subcomplex of $\SepUnb(S)$
whose vertices are the highly unbalanced curves on $S$ that are contained in $S'$.  We
then have:

\begin{lemma}
\label{lemma:sepunbconnected2}
For some $h \geq 0$ and $b \geq 2$,
let $S$ be a compact connected oriented genus-$h$ surface with $2b$ boundary components, divided
into $b$ black and $b$ purple boundary components.  Let $S'$ be a connected subsurface
of $S$ containing all the purple boundary components.  Letting $h'$ be the genus of $S'$,
assume that $h'+b \geq 3$.  Then $\SepUnb(S,S')$ is connected.
\end{lemma} 
\begin{proof}
The proof is similar to that of Lemma \ref{lemma:sepunbconnected}.  The main difference
is that we reverse the roles of black and purple boundary components, and also
only look at arcs that live in $S'$.  We will give the proof, but because of these
similarities we will not illustrate it with figures.

Let $\Delta$ be a set consisting of exactly one point in each purple boundary component
of $S$.  When we talk about arcs connecting purple boundary components, we mean 
arcs connecting points of $\Delta$.
Since $h'+b \geq 3$, Theorem \ref{theorem:arcnosepdist} says that $\ArcNosepDist(S',\Delta)$ is
connected.  We will
construct a map $\phi$ from the vertices of $\ArcNosepDist(S',\Delta)$
to the vertices of $\SepUnb(S,S')$ satisfying the following two properties:
\begin{itemize}
\item[1.] If $\{\alpha_0, \alpha_1\}$ is an edge of $\ArcNosepDist(S',\Delta)$,
then there is a path in $\SepUnb(S,S')$ from $\phi(\alpha_0)$ to $\phi(\alpha_1)$.
\item[2.] Each vertex of $\SepUnb(S,S')$ is connected by a path in $\SepUnb(S,S')$ to $\phi(\beta)$ for some
vertex $\beta$ of $\ArcNosepDist(S',\Delta)$.
\end{itemize}
Since $\ArcNosepDist(S',\Delta)$ is connected, these two facts will imply that
$\SepUnb(S,S')$ is connected.

For a vertex $\alpha$ of $\ArcNosepDist(S',\Delta)$, let
$\phi(\alpha)$ be the following simple closed curve:
\begin{itemize}
\item Assume that $\alpha$ connects the purple boundary component $\partial$ to the purple
boundary component $\partial'$.  Then $\phi(\alpha)$ is the boundary component
of a regular neighborhood of $\alpha \cup \partial \cup \partial'$ that lies in the interior
of $S'$.
\end{itemize}
Considered as a curve in $S$, the curve $\phi(\alpha)$ is highly unbalanced, and thus forms a vertex of $\SepUnb(S,S')$.

Consider an edge $\{\alpha_0, \alpha_1\}$ of $\ArcNosepDist(S',\Delta)$.  Since
$\alpha_0 \cup \alpha_1$ does not separate $S'$, we can find a simple closed separating curve
$\gamma$ in $S'$ that is disjoint from $\alpha_0 \cup \alpha_1$ and on one
side bounds all the purple boundary components of $S$ and none of the other
boundary components of $S'$.  The curve $\gamma$ separates $S$, and as a curve
in $S$ is highly unbalanced.  After possibly removing repeated vertices,
the vertices $\phi(\alpha_0),\gamma,\phi(\alpha_1)$ form an edge path
in $\SepUnb(S,S')$.  Item 1 above follows.

Now consider a vertex $\delta$ of $\SepUnb(S,S')$.  Since $\delta$ is highly unbalanced, it
must bound a subsurface $T$ containing at least $2$ purple boundary components $\partial$
and $\partial'$.  The intersection $T \cap S'$ is connected and contains $\partial$ and $\partial'$.
Letting $\beta$ be an arc in $T \cap S'$ connecting $\partial$ to $\partial'$,
the arc $\beta$ is a vertex of $\ArcNosepDist(S',\Delta)$ such that
$\phi(\beta)$ is either disjoint from or equal to $\delta$.
In either case, $\delta$ is connected by a path in $\SepUnb(S,S')$ to $\phi(\beta)$, as in item 2
above.
\end{proof}

\subsection{Simple connectivity of the highly unbalanced curve complex}

We now show that increasing the bound $h+b \geq 3$ from Lemma \ref{lemma:sepunbconnected}
to $h+b \geq 4$ ensures that $\SepUnb(S)$ is not just connected, but simply connected:

\begin{lemma}
\label{lemma:sepunb1connected}
For some $h \geq 0$ and $b \geq 2$, 
let $S$ be a compact connected oriented genus-$h$ surface with $2b$ boundary components, divided
into $b$ black and $b$ purple boundary components.  Assume that $h+b \geq 4$.
Then $\SepUnb(S)$ is simply connected.
\end{lemma}
\begin{proof}
Lemma \ref{lemma:sepunbconnected} implies that $\SepUnb(S)$ is connected, so it is enough
to show that it has a trivial fundamental group.
Let $\Delta$ be a set consisting of exactly one point in each black boundary component
of $S$.  When we talk about arcs connecting black boundary components, we mean 
arcs connecting points of $\Delta$.
Define $Z$ to be the simplicial complex whose $p$-simplices are sets
$\sigma = \{\eta_0,\ldots,\eta_p\}$ where:
\begin{itemize}
\item Each $\eta_i$ is either an essential arc connecting two distinct points of $\Delta$
and not separating $S$ or a highly unbalanced closed curve.  In other words, $\eta_i$
is either a vertex of $\ArcNosepDist(S,\Delta)$ or $\SepUnb(S)$.
\item The $\eta_i$ can be realized such that the closed curves and the interiors of the arcs
in $\{\eta_0,\ldots,\eta_p\}$ are disjoint.  The arcs are allowed to share endpoints.
\item If $\sigma$ contains a vertex of $\ArcNosepDist(S,\Delta)$, then the subset
of $\sigma$ consisting of vertices of $\ArcNosepDist(S,\Delta)$ is a simplex
of $\ArcNosepDist(S,\Delta)$.  In other words, the union of the arcs
in $\sigma$ does not separate $S$.
\end{itemize}
The simplicial complex $Z$ contains $\ArcNosepDist(S,\Delta)$ and
$\SepUnb(S)$ as subcomplexes, and every simplex of $Z$ can be written
as $\sigma_1 \sqcup \sigma_2$ where $\sigma_1$ is either empty or a simplex
of $\ArcNosepDist(S,\Delta)$ and $\sigma_2$ is either empty or a simplex
of $\SepUnb(S)$.

Theorem \ref{theorem:arcnosepdist} says that $\ArcNosepDist(S,\Delta)$ is
$(2h+b-3)$-connected.  Since we are assuming that $h+b \geq 4$, this
implies that $\ArcNosepDist(S,\Delta)$ is $1$-connected.  To prove that
the fundamental group of $\SepUnb(S)$ is trivial, it is therefore enough
to prove the following:
\begin{itemize}
\item Every loop in $\SepUnb(S)$ can be homotoped in $Z$ to a loop
whose image lies in $\ArcNosepDist(S,\Delta)$.
\item $\pi_i(Z,\SepUnb(S)) = 0$ for $i \leq 2$.
\end{itemize}
We prove these as follows:

\begin{claim}{1}
\label{claim:sepunb1connected.1}
Every loop in $\SepUnb(S)$ can be homotoped in $Z$ such that
its image lies in $\ArcNosepDist(S,\Delta)$.
\end{claim}

By simplicial approximation, it is enough to prove this for closed edge paths $\ell$
in the $1$-skeleton of $\SepUnb(S)$.  Enumerate the vertices of this closed
edge path $\ell$ as
$\gamma_0,\gamma_1,\ldots,\gamma_n$,
so each $\gamma_i$ is a highly unbalanced essential simple closed separating curve, the curves 
$\gamma_i$ and $\gamma_{i+1}$ are distinct and disjoint for $0 \leq i < n$, and $\gamma_n = \gamma_0$.
For the rest of the proof of Claim \ref{claim:sepunb1connected.1}, 
subscripts should always be interpreted modulo $n$.

For $0 \leq i < n$, the curve $\gamma_i$ divides $S$ into two subsurfaces.  Since $\gamma_i$
is highly unbalanced, exactly one of these subsurfaces contains at least two more black
boundary components than purple boundary components.\footnote{The other subsurface contains
at least two more purple boundary components than black boundary components.}  Call
this subsurface $T_i$.
The subsurface $T_i$ contains at least two black boundary components, so we can
find an arc $\alpha_i$ in $T_i$ connecting two black boundary components.  This
arc is a vertex in $\ArcNosepDist(S,\Delta)$.  The vertices
$\gamma_i$ and $\alpha_i$ of $Z$ are joined by an edge.  

We will construct a path $\rho_i$ in $\ArcNosepDist(S,\Delta)$ from $\alpha_i$ to $\alpha_{i+1}$ such that
the closed edge path $\ell$ made up of the $\gamma_j$
is homotopic in $Z$ to the closed path in $\ArcNosepDist(S,\Delta)$ obtained
by concatenating the $\rho_j$ as in the following figure:
\Figure{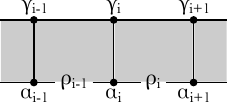}
Once we have constructed the paths $\rho_j$, to construct
the homotopy it is enough to prove that for $0 \leq i < n$ the closed path
\[\begin{tikzcd}
\gamma_i \arrow[no head]{r} & \alpha_i \arrow[no head]{r}{\rho_i} & \alpha_{i+1} \arrow[no head]{r} & \gamma_{i+1} \arrow[no head]{r} & \gamma_i
\end{tikzcd}\]
is nullhomotopic.  We will call this the $i^{\text{th}}$ {\em distinguished square}.
Fixing some $0 \leq i < n$, we construct $\rho_i$ as follows.  There are three cases,
which we treat as the following three subclaims:

\begin{subclaim}{1.1 (disjoint)}
This holds when $T_i$ and $T_{i+1}$ are disjoint.
\end{subclaim}

Here is an example of what this might look like:
\Figure{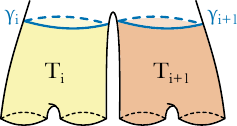}
Since $T_i$ and $T_{i+1}$ are disjoint, the arcs $\alpha_i$ and
$\alpha_{i+1}$ are disjoint and $\alpha_i \cup \alpha_{i+1}$ does not separate
$S$.  We can therefore take $\rho_i$ to be the edge from $\alpha_i$
to $\alpha_{i+1}$.
The vertices $\{\gamma_i,\gamma_{i+1},\alpha_i,\alpha_{i+1}\}$ form a $3$-simplex in $Z$,
so the $i^{\text{th}}$ distinguished square is indeed nullhomotopic.

\begin{subclaim}{1.2 (nested)}
This holds when $T_i$ and $T_{i+1}$ are nested, so either $T_i \subset T_{i+1}$
or $T_{i+1} \subset T_i$.
\end{subclaim}

Both cases are similar, so for concreteness we will handle
the case where $T_i \subset T_{i+1}$.  Here are some examples of what this might look like:
\Figure{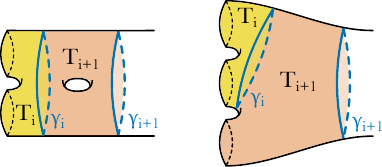}
As is clear from the above figure, $T_{i+1}$ either has positive genus or has at
least $3$ black boundary components from $S$.  In either case, Theorem \ref{theorem:arcnosepdist}
implies that we can find an edge path $\rho_i$ in $\ArcNosepDist(S,\Delta)$ from $\alpha_i$
to $\alpha_{i+1}$ consisting of arcs contained in $T_{i+1}$.  Each vertex
of $\rho_i$ is disjoint from $\gamma_{i+1}$, so we can homotope the $i^{\text{th}}$
distinguished square to a point as in the following figure:
\Figure{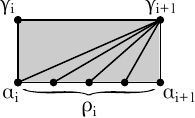}
The claim follows in this case.

\begin{subclaim}{1.3 (not disjoint and not nested)}
This holds when $T_i$ and $T_{i+1}$ intersect but are not nested.
\end{subclaim}

As in the following figure, the curves $\gamma_i$ and $\gamma_{i+1}$ divide
$S$ into three subsurfaces $A$ and $B$ and $C$ such that
$T_i = B \cup C$ and $T_{i+1} = A \cup B$:
\Figure{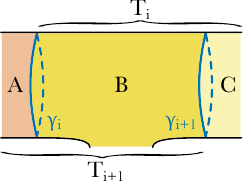}
For a subsurface $D$ of $S$, write $\black(D)$ and $\purple(D)$ for the number
of black and purple boundary components of $S$ contained in $D$.  By the
definition of $T_i = B \cup C$ and $T_{i+1} = A \cup B$, we have
\begin{align*}
\black(B) + \black(C) &\geq \purple(B)+\purple(C)+2,\\
\black(A) + \black(B) &\geq \purple(A)+\purple(B)+2.
\end{align*}
Since $S = A \cup B \cup C$ has the same number of black and purple boundary
components, we also have
\[\black(A)+\black(B)+\black(C) = \purple(A)+\purple(B)+\purple(C).\]
Combining the above three equations, we deduce that
\[\black(B) \geq \purple(B) + 4.\]
In particular, $B$ has at least $4$ black boundary components.  We can therefore
find a vertex $\beta$ of $\ArcNosepDist(S,\Delta)$ lying entirely in $B$.

The arc $\beta$ is disjoint from both $\gamma_i$ and $\gamma_{i+1}$, so $\{\beta,\gamma_i,\gamma_{i+1}\}$
is a simplex of $Z$.  Since $T_i = B \cup C$ and $T_{i+1} = A \cup B$ contain $B$, they also contain
at least $4$ black boundary components.  Theorem \ref{theorem:arcnosepdist}
therefore implies we can find:
\begin{itemize}
\item an edge path $\rho'_i$ in $\ArcNosepDist(S,\Delta)$ from $\alpha_i$ to $\beta$ consisting
of arcs contained in $T_i$; and
\item an edge path $\rho''_i$ in $\ArcNosepDist(S,\Delta)$ from $\beta$ to $\alpha_{i+1}$ consisting
of arcs contained in $T_{i+1}$.
\end{itemize}
Let $\rho_i$ be the edge path from $\alpha_i$ to $\alpha_{i+1}$ obtained by
concatenating $\rho'_i$ and $\rho''_i$.  Each vertex of $\rho'_i$ is disjoint from $\gamma_i$
and each vertex of $\rho''_i$ is disjoint from $\gamma_{i+1}$.  We can therefore
homotope the $i^{\text{th}}$ distinguished square to a point as in the following figure:
\Figure{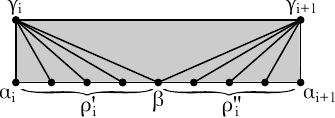}
The claim follows in this case.

\begin{claim}{2}
We have $\pi_i(Z,\SepUnb(S)) = 0$ for $i \leq 2$.
\end{claim}

We will do this with a link argument.
Let $\sigma = \{\alpha_0,\ldots,\alpha_p\}$ be a $p$-simplex of $\ArcNosepDist(S,\Delta)$ and let
$L$ be the intersection of the link of $\sigma$ in $Z$ with $\SepUnb(S)$.
By Lemma \ref{lemma:linkargument}, it is enough to prove that $L$ is $2-p-1=1-p$ connected.
This is only nontrivial for $p=0$ and $p=1$ and $p=2$.  We divide this into three subclaims:

\begin{subclaim}{2.1 ($p=0$)}
Let $\sigma = \{\alpha_0\}$ contain a single vertex $\alpha_0$
of $\ArcNosepDist(S,\Delta)$.  Then $L$ is $1$-connected.
\end{subclaim}

In fact, $L$ is contractible.  To see this, let $\gamma$ be the boundary component lying
in the interior of $S$ of a regular neighborhood of $\alpha_0$ and the two black boundary components
that are joined by $\alpha_0$:
\Figure{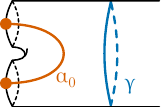}
The curve $\gamma$ is a vertex of $L$, and the curves representing every other
vertex of $L$ are disjoint from $\gamma$.  It follows that $L$ is a cone on $\gamma$,
and in particular is contractible.

\begin{subclaim}{2.2 ($p=1$)}
Let $\sigma = \{\alpha_0,\alpha_1\}$ be an edge of $\ArcNosepDist(S,\Delta)$.
Then $L$ is $0$-connected.
\end{subclaim}

Let $S'$ be the complement of an open regular neighborhood of the union of $\alpha_0$ and $\alpha_1$ together
with the boundary components at their endpoints.  The complex $L$ is isomorphic
to the complex $\SepUnb(S,S')$ of highly unbalanced curves in $S$ that lie in $S'$ 
(see \S \ref{section:unbalanced2}).  Recall that $S$ is a genus-$h$ surface with
$2b$ boundary components.  Letting $h'$ be the genus of $S'$, Lemma \ref{lemma:sepunbconnected2}
says that $\SepUnb(S,S')$ is connected if $h' + b \geq 3$.  Our assumption
is that $h+b \geq 4$, so what we must prove is that $h'$ is either $h$ or $h-1$.

The surface $S'$ is homeomorphic to the surface obtained by cutting $S$ open along
$\alpha_0$ and $\alpha_1$. Cutting a surface $T$ open along an arc $\beta$ connecting two points on its boundary
has the following effect:
\begin{itemize}
\item If $\beta$ connects points on two different boundary components of $T$, then
those boundary components merge and the resulting surface has one fewer boundary component than $T$.
\item If $\beta$ connects two points on the same boundary component of $T$, then
that boundary component splits and the resulting surface has one more boundary component than $T$.
\end{itemize}
Since $\alpha_0$ and $\alpha_1$ each connect points on two different boundary components,
the surface $S'$ either has $2b$ or $2b-2$ boundary components.  Each
cut causes the Euler characteristic to go up by $1$, so $\chi(S') = \chi(S)+2$.  We conclude
that $S'$ is either
\begin{itemize}
\item a genus $h$ surface with $2b-2$ boundary components; or
\item a genus $h-1$ surface with $2b$ boundary components.
\end{itemize}
In particular, the genus $h'$ of $S'$ is either $h$ or $h-1$, as claimed.
 
\begin{subclaim}{2.3 ($p=2$)}
Let $\sigma = \{\alpha_0,\alpha_1,\alpha_2\}$ be a $2$-simplex
of $\ArcNosepDist(S,\Delta)$.  Then $L$ is $(-1)$-connected, i.e., nonempty.
\end{subclaim}

Since $\alpha_0 \cup \alpha_1 \cup \alpha_2$ does not separate $S$, we can find
a simple closed separating curve $\gamma$ in $S$ that is disjoint from all the $\alpha_i$
such that all the black boundary components of $S$ are on one side of $\gamma$
and all the purple boundary components are on the other side of $\gamma$.  The
curve $\gamma$ is a vertex of $L$.
\end{proof}

\section{Cycle complex}
\label{section:cyclecomplex}

Fix $g \geq 1$.
We now introduce Bestvina--Bux--Margalit's cycle complex.  In addition to the original
paper \cite{BBMTorelli}, other expositions include \cite{HatcherMargalit} and
\cite{PutmanCycle}.  For the results we need, we will cite whichever of the
sources \cite{BBMTorelli, HatcherMargalit, PutmanCycle} states the result we
need explicitly.  However, everything we say was certainly known
to Bestvina--Bux--Margalit when they wrote \cite{BBMTorelli}.

\subsection{Oriented multicurves}

An {\em oriented multicurve} on $\Sigma_g$ is an unordered collection $\Gamma = \{\gamma_1,\ldots,\gamma_k\}$ 
of oriented essential simple closed curves on $\Sigma_g$ such that:
\begin{itemize}
\item the $\gamma_i$ are pairwise disjoint; and
\item as unoriented curves, the $\gamma_i$ are pairwise non-isotopic.
\end{itemize}
We will always identify isotopic oriented multicurves.  A {\em submulticurve}
of $\Gamma$ is an oriented multicurve $\Gamma'$ such that $\Gamma' \subset \Gamma$.

\subsection{Weighted oriented multicurves}

A {\em weighted oriented multicurve} is a formal expression
$\bm = c_1 \gamma_1 + \cdots + c_k \gamma_k$, where $c_1,\ldots,c_k \in \R$ and
$\Gamma = \{\gamma_1,\ldots,\gamma_k\}$ is an oriented multicurve.  The coefficient
$c_i \in \R$ is the {\em weight} of $\gamma_i$.  The {\em support} of $\bm$ is the submulticurve
$\supp(\bm)$  consisting of the $\gamma_i$ such that $c_i \neq 0$.  We will identify two weighted oriented
multicurves if they differ by a sequence of insertions and deletions of oriented curves with
weight $0$.  The weighted oriented multicurve $\bm = c_1 \gamma_1 + \cdots + c_k \gamma_k$
is {\em positively weighted} if $c_i \geq 0$ for all $1 \leq i \leq k$.  This
implies that $c_i>0$ for all $i$ such that $\gamma_i \in \supp(\bm)$.

\subsection{Cycles}

Let $\bm = c_1 \gamma_1 + \cdots + c_k \gamma_k$ be a weighted oriented multicurve.  The
homology class represented by $\bm$ is
\[[\bm] = c_1 [\gamma_1] + \cdots + c_k [\gamma_k] \in \HH_1(\Sigma_g;\R) \cong \R^{2g}.\]
Fix a primitive $v \in \HH_1(\Sigma_g) \cong \Z^{2g}$.  As a set, the unreduced cycle complex $\CycleUnred_v$
is the set of all positively weighted oriented multicurves $\bm$ with $[\bm] = v$.
We will define a topology on $\CycleUnred_v$ below.  Intuitively, we move
around in $\CycleUnred_v$ by varying the weights on a positively weighted oriented
multicurve while keeping the homology class it represents constant.

\subsection{Cells}

Let $\Gamma$ be an oriented multicurve.  The {\em cell} of $\CycleUnred_v$ associated
to $\Gamma$ is the set
\[\Cell_v(\Gamma) = \Set{$\bm \in \CycleUnred_v$}{$\supp(\bm) \subset \Gamma$}.\]
We allow $\Gamma = \emptyset$, in which case $\Cell_v(\Gamma) = \emptyset$.
We say that $\Gamma$ is {\em nondegenerate} and that $\Cell_v(\Gamma)$ is a
{\em nondegenerate cell} if there exists some $\bm \in \Cell_v(\Gamma)$
with $\supp(\bm) = \Gamma$.  

Writing $\Gamma = \{\gamma_1,\ldots,\gamma_k\}$, we can embed
$\Cell_v(\Gamma)$ into $\R^k_{\geq 0}$ by taking a point $\bm = c_1 \gamma_1 + \cdots + c_k \gamma_k$
of $\Cell_v(\Gamma)$ to $(c_1,\ldots,c_k) \in \R^k_{\geq 0}$.  The image of $\Cell_v(\Gamma)$ in $\R^k_{\geq 0}$
is a polyhedron (possibly noncompact or empty).  We will identify $\Cell_v(\Gamma)$
with this polyhedron.  Up to affine equivalence, this polyhedral structure on
$\Cell_v(\Gamma)$ does not depend on our ordering of the $\gamma_i$.

Assume that $\Cell_v(\Gamma)$ is a nondegenerate cell.
The nonempty proper faces of $\Cell_v(\Gamma)$ are obtained by setting some of the weights
to zero.  They are exactly the cells $\Cell_v(\Gamma')$ as $\Gamma'$
ranges over proper nonempty nondegenerate submulticurves of $\Gamma$.
Moreover, if $\Gamma_1$ and $\Gamma_2$ are two oriented multicurves, then
$\Cell_v(\Gamma_1) \cap \Cell_v(\Gamma_2) = \Cell_v(\Gamma_1 \cap \Gamma_2)$.
Here we emphasize that $\Gamma_1 \cap \Gamma_2$ is obtained by intersecting
the sets of {\em isotopy classes} of oriented simple closed curves making
up the $\Gamma_i$.

\begin{example}
\label{example:cells1dex}
Here are three examples of $1$-dimensional cells:
\Figure{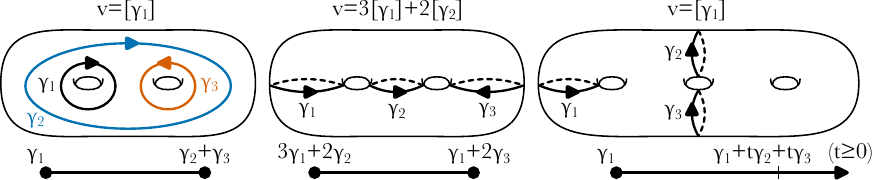}
The left-hand and middle cells are compact, and the right-hand cell is noncompact.
\end{example}

\subsection{Topology on unreduced cycle complex}

The set $\CycleUnred_v$ is the union of the $\Cell_v(\Gamma)$ as $\Gamma$
ranges over all nondegenerate oriented multicurves.
Since each such $\Cell_v(\Gamma)$ is a polyhedron, it has a topology.
We give $\CycleUnred_v$ the weak topology with respect to these subspaces,
so a set $U \subset \CycleUnred_v$ is open if and only if
$U \cap \Cell_v(\Gamma)$ is open for all nondegenerate oriented multicurves.

\subsection{Reduced cycle complex}

This almost makes $\CycleUnred_v$ into a polyhedral complex.  The only
issue is that some of its cells are noncompact.  We will say that
a nondegenerate oriented multicurve $\Gamma$ is {\em reduced} if $\Cell_v(\Gamma)$ is
compact, in which case we will say that $\Cell_v(\Gamma)$ is a {\em reduced cell}.
The following says that
roughly speaking the only way for a cell of $\CycleUnred_v$ to
be nonreduced is the one underlying the nonreduced cell in Example \ref{example:cells1dex}:

\begin{lemma}[{\cite[Proposition 3]{HatcherMargalit} or \cite[Lemma 3.4]{PutmanCycle}}]
\label{lemma:reducedcriterion}
Fix $g \geq 1$.  Let $v \in \HH_1(\Sigma_g)$ be primitive and let $\Cell_v(\Gamma)$
be a nondegenerate cell of $\CycleUnred_v$.  Then $\Cell_v(\Gamma)$
is nonreduced if and only if the following holds:
\begin{itemize}
\item There exists a nonempty submulticurve $\Gamma' = \{\gamma_1,\ldots,\gamma_k\}$ of $\Gamma$
such that $[\gamma_1] + \cdots + [\gamma_k] = 0$.
\end{itemize}
\end{lemma}

The {\em cycle complex}, denoted $\Cycle_v$, is the subspace
of $\CycleUnred_v$ consisting of the union of the reduced cells.  Those cells
make $\Cycle_v$ into a polyhedral complex.

\subsection{Contractibility}

The following theorem of Bestvina--Bux--Margalit says that
both the unreduced cycle complex and the cycle complex are contractible:

\begin{theorem}[{\cite[Theorem E]{BBMTorelli} or \cite[Proposition 7]{HatcherMargalit} or \cite[Theorem 5.1]{PutmanCycle}}]
\label{theorem:cyclecontractible}
Fix $g \geq 1$.  Let $v \in \HH_1(\Sigma_g)$ be primitive.  Then $\CycleUnred_v$
is contractible and deformation retracts to $\Cycle_v$.
Consequently, $\Cycle_v$ is contractible.
\end{theorem}

\subsection{Zero sets}
\label{section:zerosets}

Our next goal is to characterize the dimension of a cell of $\CycleUnred_v$.
This requires some preliminaries.
Let $\Gamma = \{\gamma_1,\ldots,\gamma_k\}$ be an oriented multicurve.  For $c_1,\ldots,c_k \in \R$,
identify $c_1 \gamma_1 + \cdots + c_k \gamma_k$ with the point $(c_1,\ldots,c_k) \in \R^k$.
The {\em zero set} of $\Gamma$, denoted $\cZ(\Gamma)$, is
\[\cZ(\Gamma) = \Set{$c_1 \gamma_1 + \cdots + c_k \gamma_k$}{$c_1 [\gamma_1] + \cdots + c_k [\gamma_k] = 0$}.\]
This is a linear subspace of $\R^k$.  

Let $R$ be a component of $\Sigma_g$ cut open along $\gamma_1 \cup \cdots \cup \gamma_k$.  Each
boundary component $\partial$ of $R$ is a copy of a curve $\gamma$ in $\Gamma$.  The curve $\gamma$ has an orientation,
and we orient $\partial$ using this orientation.  
We say that $\partial$ is an {\em outgoing} boundary component if $R$ lies to the left of $\partial$
and an {\em incoming} boundary component if $R$ lies to the right of $\partial$.  Let
$\partial^O_1,\ldots,\partial^O_n$ be the outgoing boundary components of $R$ and
$\partial^I_1,\ldots,\partial^I_m$ be the incoming boundary components of $R$.  Identifying
each $\partial^O_i$ and $\partial^I_j$ with the corresponding curve in $\Gamma$, we have
\[0 = [\partial R] = \left(\sum_{i=1}^n [\partial^O_i]\right) - \left(\sum_{j=1}^m [\partial^I_j]\right).\]
Setting
\[\partial_z R = \left(\sum_{i=1}^n \partial^O_i\right) - \left(\sum_{j=1}^m \partial^I_j\right)\]
we therefore have $\partial_z R \in \cZ(\Gamma)$.
The ``z'' stands for ``zero''.

\begin{example}
Let $\Gamma$ and $R$ be as follows:
\Figure{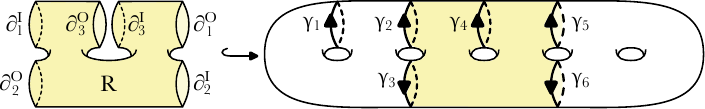}
The outgoing boundary components of $R$ are labeled by
$\partial^O_i$ and the incoming boundary components of $R$ are labeled
by $\partial^I_j$.  We then have 
\[\partial_z R = (\gamma_3+\gamma_4+\gamma_5)-(\gamma_2+\gamma_4 + \gamma_6)
               = \gamma_3+\gamma_5-\gamma_2-\gamma_6 \in \cZ(\Gamma).\qedhere\]
\end{example}

We then have the following:

\begin{lemma}[{\cite[Lemma 3.1]{PutmanCycle}}]
\label{lemma:dimzero}
Fix $g \geq 1$.  Let $\Gamma = \{\gamma_1,\ldots,\gamma_k\}$ be an oriented multicurve on $\Sigma_g$.
Let $R_1,\ldots,R_p$ be the components of $\Sigma_g$ cut open along the $\gamma_i$.  Then
$\cZ(\Gamma)$ is spanned by $\partial_z R_1,\ldots,\partial_z R_p$, and the only relation between
the $\partial_z R_i$ is $\partial_z R_1 + \cdots + \partial_z R_p = 0$.  In particular,
$\cZ(\Gamma)$ is $(p-1)$-dimensional.
\end{lemma}

\subsection{Structure of cells}
\label{section:cellstructure}
  
Let $\Cell_v(\Gamma)$ be a nondegenerate cell of $\CycleUnred_v$.  Write
$\Gamma = \{\gamma_1,\ldots,\gamma_k\}$.  Identify $\Cell_v(\Gamma)$ with
a subspace of $\R^k_{\geq 0}$ as discussed above, so $c_1 \gamma_1 + \cdots + c_k \gamma_k$
corresponds to $(c_1,\ldots,c_k)$.  Since $\Cell_v(\Gamma)$ is a nondegenerate cell,
there exists some $\bd = (d_1,\ldots,d_k) \in \R^k_{\geq 0}$ with $\bd \in \Cell_v(\Gamma)$
and $d_i > 0$ for all $1 \leq i \leq k$.  Since $\bd$ represents $v$, an element $\bc \in \R^k_{\geq 0}$
represents $v$ if and only if $\bd-\bc \in \cZ(\Gamma)$.  Consequently,
\[\Cell_v(\Gamma) = (\bd + \cZ(\Gamma)) \cap \R^k_{\geq 0}.\]
In other words, $\Cell_v(\Gamma)$ is the intersection
of a translate of $\cZ(\Gamma)$ with the nonnegative orthant $\R^k_{\geq 0}$.
Since $\Cell_v(\Gamma)$ contains $\bd \in \R^k_{>0}$, we conclude the following:

\begin{lemma}
Fix $g \geq 1$.  Let $v \in \HH_1(\Sigma_g)$ be primitive.  Let
$\Cell_v(\Gamma)$ be a nondegenerate cell of $\CycleUnred_v$.
Then the dimension of the polyhedron $\Cell_v(\Gamma)$ equals the dimension
of the linear subspace $\cZ(\Gamma)$.
\end{lemma}

Combined with Lemma \ref{lemma:dimzero}, this implies the following:

\begin{corollary}[{\cite[Lemma 2.1]{BBMTorelli} or \cite[Proposition 5]{HatcherMargalit} or \cite[Corollary 3.2]{PutmanCycle}}]
\label{corollary:celldim}
Fix $g \geq 1$.  Let $v \in \HH_1(\Sigma_g)$ be primitive.  Let
$\Cell_v(\Gamma)$ be a nondegenerate cell of $\CycleUnred_v$.
Write $\Gamma = \{\gamma_1,\ldots,\gamma_k\}$, and assume that $\Sigma_g$
cut open along the $\gamma_i$ has $p$ components.  Then $\Cell_v(\Gamma)$
is $(p-1)$-dimensional.
\end{corollary}

We already gave some $1$-dimensional cells in Example \ref{example:cells1dex},
and the reader should verify that their curves cut the surface into $2$ components.
Here are some examples of $2$-dimensional cells that illustrate
the fact that the cells need not be simplices (cf.\ \cite[Figures 1--2]{BBMTorelli}):

\begin{example}
The following $2$-cells are a triangle and a square:
\Figure{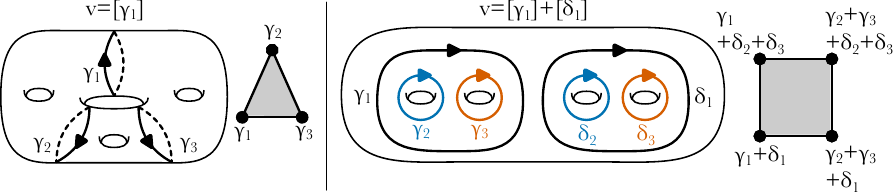}
In both examples, the complement of the multicurve has $3$ connected components.
\end{example}

\begin{example}
The following $2$-cell is a pentagon:
\Figure{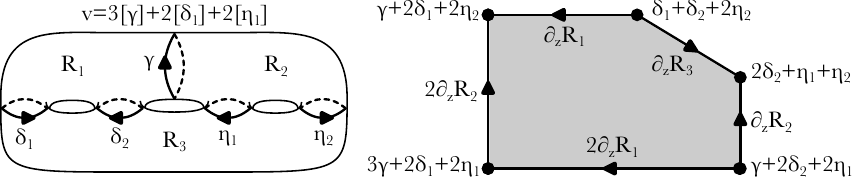}
The boundary edges are oriented and labeled with the multiples of $\partial_z R_j$
that are added to get between the vertices.  Going all around the boundary clockwise
should add $0$, and indeed it adds
\[2\partial_z R_1 + 2 \partial_z R_2 - \partial_z R_1 + \partial_z R_3 - \partial_z R_2 = \partial_z R_1 + \partial_z R_2 + \partial_z R_3 = 0.\qedhere\]
\end{example}

\begin{remark}
It is an enlightening exercise to construct $2$-dimensional cells that are hexagons.  We will not need it, but one can show
that all the $2$-dimensional reduced cells are either triangles, quadrilaterals, pentagons, or hexagons.
\end{remark}

\subsection{Vertices}

The reader might have noticed that in all our examples, the vertices of
the cells have integral coefficients.  This always holds:

\begin{lemma}[{\cite[Proposition 6]{HatcherMargalit} or \cite[Lemma 3.3]{PutmanCycle}}]
\label{lemma:vertices}
Fix $g \geq 1$.  Let $v \in \HH_1(\Sigma_g)$ be primitive.  The vertices of
$\CycleUnred_v$ are exactly the points of the form
$c_1 \gamma_1 + \cdots + c_k \gamma_k$, where:
\begin{itemize}
\item the set $\{\gamma_1,\ldots,\gamma_k\}$ is an oriented multicurve on $\Sigma_g$; and
\item the union $\gamma_1 \cup \cdots \cup \gamma_k$ does not separate $\Sigma_g$; and
\item the coefficients $c_1,\ldots,c_k$ are positive integers satisfying
$v = c_1 [\gamma_1] + \cdots + c_k [\gamma_k]$.
\end{itemize}
\end{lemma}

\subsection{Links}

Let $\Gamma$ be an oriented multicurve such that $\Cell_v(\Gamma)$ is a nondegenerate
$p$-dimensional cell of $\CycleUnred_v$.  Our next goal is to characterize
oriented multicurves $\Delta$ with $\Gamma \subset \Delta$ 
such that $\Cell_v(\Delta)$ is a nondegenerate $(p+1)$-dimensional
cell of $\CycleUnred_v$.  This implies that $\Cell_v(\Gamma)$ is a codimension-$1$
face of $\Cell_v(\Delta)$.

For this, we need a definition.  Let $R$ be a connected compact oriented surface with boundary.
We define oriented multicurves on $R$ exactly like we did on closed surfaces.  The only caveat
is that essential curves on $R$ are not allowed to be homotopic to components of $\partial R$,
so an essential simple closed curve on $R$ is a simple closed curve in its interior that does not bound
a disk or cobound an annulus with a component of $\partial R$.  
An oriented multicurve $\Delta_0$ on $R$ is {\em purely separating} if it satisfies the following conditions:
\begin{itemize}
\item The curves in $\Delta_0$ separate $R$ into connected subsurfaces $R'$ and $R''$, but no proper
submulticurve of $\Delta_0$ separates $R$.
\item After possibly reordering $R'$ and $R''$, we have that $R'$ lies to the left of
all the curves in $\Delta_0$ and $R''$ lies to the right of all the curves in $\Delta_0$.
\end{itemize}
Here is an example:
\Figure{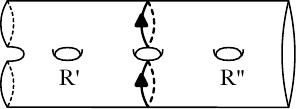}
With this definition, we have the following:

\begin{lemma}
\label{lemma:link}
Fix $g \geq 1$.  Let $v \in \HH_1(\Sigma_g)$ be primitive.  
Let $\Gamma$ be an oriented multicurve such that $\Cell_v(\Gamma)$ is a nondegenerate
$p$-dimensional cell of $\CycleUnred_v$.  Then the oriented multicurves
$\Delta$ with $\Gamma \subset \Delta$ such that $\Cell_v(\Delta)$ is a nondegenerate $(p+1)$-dimensional
cell of $\CycleUnred_v$ are exactly those of the form $\Delta = \Gamma \sqcup \Delta_0$,
where $\Delta_0$ satisfies the following:
\begin{itemize}
\item[$(\dagger)$] There exists a connected component $R$ of $\Sigma_g$ cut open along the curves in $\Gamma$
such that $\Delta_0$ is a purely separating oriented multicurve on $R$.
\end{itemize}
\end{lemma}
\begin{proof}
Since $\Cell_v(\Gamma)$ is nondegenerate, we can find a positively weighted oriented multicurve
$\bm_{\Gamma} \in \Cell_v(\Gamma)$ on which
each curve in $\Gamma$ has a strictly positive weight.  We divide the proof into two parts:

\begin{unnumberedclaim}
Let $\Delta = \Gamma \sqcup \Delta_0$, where $\Delta_0$ satisfies $(\dagger)$.  Then
$\Cell_v(\Delta)$ is a nondegenerate $(p+1)$-dimensional cell of $\CycleUnred_v$.
\end{unnumberedclaim}

Since $\Cell_v(\Gamma)$ is $p$-dimensional, it follows that $\Gamma$ separates $\Sigma_g$ into
$p+1$ subsurfaces (see Corollary \ref{corollary:celldim}).  By $(\dagger)$, the oriented multicurve
$\Delta$ separates $\Sigma_g$ into $p+2$ subsurfaces.  To prove the
claim, we must find a positively weighted oriented multicurve in $\Cell_v(\Delta)$ on which
each curve in $\Delta$ has a strictly positive weight.
Let $R$ be as in $(\dagger)$.  Write $\Delta_0 = \{\delta_1,\ldots,\delta_n\}$.
Since $\Delta_0$ is a purely separating oriented multicurve on $R$,
there exists a component $R'$ of $R$ cut open along $\Delta_0$ such that each $\delta_i$
is a boundary component of $R'$ with $R'$ on its left.  It follows that
\[\partial_z R' = \delta_1 + \cdots +\delta_n + \bu,\]
where $\bu$ is an integer linear combination of curves in $\Gamma$.  For a small enough $\epsilon>0$,
$\epsilon \bu + \bm_{\Gamma}$ is a positively weighted oriented multicurve on which
each curve in $\Gamma$ has a strictly positive weight.  Setting
\[\bm_{\Delta} = \bm_{\Gamma} + \epsilon \partial_z R' = \bm_{\Gamma} + \epsilon \delta_1 + \cdots + \epsilon \delta_n + \epsilon \bu,\]
it follows that $\bm_{\Delta} \in \Cell_v(\Delta)$ and that
$\bm_{\Delta}$ is a positively weighted oriented multicurve on which
each curve in $\Delta$ has a strictly positive weight.

\begin{unnumberedclaim}
Let $\Delta$ be an oriented multicurve 
with $\Gamma \subset \Delta$ such that $\Cell_v(\Delta)$ is a nondegenerate $(p+1)$-dimensional
cell of $\CycleUnred_v$.  Then $\Delta = \Gamma \sqcup \Delta_0$, where
$\Delta_0$ satisfies $(\dagger)$.
\end{unnumberedclaim}

Set $\Delta_0 = \Delta \setminus \Gamma$, so $\Delta = \Gamma \sqcup \Delta_0$.  We must
prove that $\Delta_0$ satisfies $(\dagger)$.  Since $\Cell_v(\Gamma)$ is
$p$-dimensional, the oriented curves in $\Gamma$ separate $\Sigma_g$ into $p+1$ subsurfaces
$R_1,\ldots,R_{p+1}$ (see Corollary \ref{corollary:celldim}).   
Since $\Cell_v(\Delta) = \Cell_v(\Gamma \sqcup \Delta_0)$ is $(p+1)$-dimensional, the curves
in $\Delta_0$ must separate one of the $R_i$ into two subsurfaces and not separate
any of the other $R_j$.  Reordering the $R_i$, we can assume that the following hold:
\begin{itemize}
\item The curves in $\Delta_0$ separate $R_1$ into subsurfaces $R'_1$ and $R''_1$.  Choose these
such that $R'_1$ lies to the left of one of the curves in $\Delta_0$ and $R''_1$ to its right.
\item For $2 \leq i \leq p+1$, the curves in $\Delta_0$ do not separate $R_i$.  Let $S_i$ be
the result of cutting $R_i$ open along the curves in $\Delta_0$.
\end{itemize}
We will prove that $\Delta_0$ satisfies $(\dagger)$ with $R = R_1$, i.e., that $\Delta_0$ is a purely
separating multicurve in $R_1$.  To do this, it is enough to prove that each curve
in $\Delta_0$ appears in $\partial_z R'_1$ with weight $1$.  Indeed, this will imply
that all the curves in $\Delta_0$ lie in $R_1$, so $S_i = R_i$ for $2 \leq i \leq p+1$.
It will also imply that each curve in $\Delta_0$ has $R'_1$ to its left and $R''_1$ to its right.
From this, we see $\Delta_0$ is a purely separating multicurve in $R_1$, as desired.

It remains to prove that each curve
in $\Delta_0$ appears in $\partial_z R'_1$ with weight $1$.
As we discussed in \S \ref{section:cellstructure}, the cell $\Cell_v(\Delta)$ is the intersection
of $\bm_{\Gamma} + \cZ(\Delta)$ with the nonnegative orthant.  Lemma \ref{lemma:dimzero} implies that\footnote{Here
we are using the relation in Lemma \ref{lemma:dimzero} to eliminate the generator $\partial_z R''_1$.}
\[\cZ(\Delta) = \Span{\partial_z R'_1,\partial_z S_2,\ldots,\partial_z S_{p+1}}.\]
Since $\Cell_v(\Delta)$ is nondegenerate, it must contain a point on which each curve in $\Delta_0$
has a positive weight.  We can therefore find $\lambda_1,\ldots,\lambda_{p+1} \in \R$ with the following property:
\begin{itemize}
\item Letting $\bm_{\Delta} = \bm_{\Gamma} + \lambda_1 \partial_z R'_1 + \lambda_2 \partial_z S_2 + \cdots + \lambda_{p+1} \partial_z S_{p+1}$, each curve in $\Delta_0$ appears in $\bm_{\Delta}$ with strictly positive weight.
\end{itemize}
For $2 \leq i \leq p+1$, since the curves
in $\Delta_0$ do not separate $R_i$, it follows that none of the curves in $\Delta_0$ has
nonzero weight in $\partial_z S_i$.  We conclude that 
each curve in $\Delta_0$ appears in $\lambda_1 \partial_z R'_1$ with strictly positive weight.
By assumption, $R'_1$ lies to the left of one curve in $\Delta_0$, so one curve in $\Delta_0$
appears in $\partial_z R'_1$ with weight $1$.  This implies that $\lambda_1 > 0$, so
each curve in $\Delta_0$ appears in $\partial_z R'_1$ with strictly positive weight, i.e., with
weight $1$.  The claim follows.
\end{proof}

\section{The height function}
\label{section:morse}

Fix $g \geq 1$.  Let $v \in \HH_1(\Sigma_g)$ be primitive.  In this section, we will connect
our main theorem to $\Cycle_v$ using Hatcher--Margalit's height function.

\subsection{Complex of homologous curves}
\label{section:embedcv}

We start by recalling some facts from the introduction.
Let $\CH_v$ be the complex of homologous curves.  Recall that this is the simplicial complex
whose $p$-simplices are sets $\Gamma = \{\gamma_0,\ldots,\gamma_p\}$ of isotopy classes of disjoint oriented simple
closed curves such that $[\gamma_i] = v$ for all $0 \leq i \leq p$.  Cutting $\Sigma_g$ open along the $\gamma_i$
separates $\Sigma_g$ into $p+1$ subsurfaces; for instance, here is a $2$-simplex:
\Figure{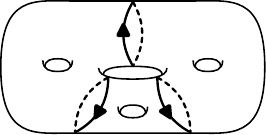}
The corresponding cell $\Cell_v(\Gamma)$ of $\Cycle_v$ is the $p$-simplex
\[\Set{$t_0 \gamma_0 + \cdots + t_p \gamma_p$}{$t_0,\ldots,t_p \geq 0$,\ $t_0 + \cdots + t_p = 1$}.\]
This is reduced and nondegenerate.
We will identify $\CH_v$ with a subcomplex of $\Cycle_v$ by identifying a $p$-simplex
$\Gamma$ of $\CH_v$ with the $p$-simplex $\Cell_v(\Gamma)$ of $\Cycle_v$.

\subsection{Height function}

Theorem \ref{maintheorem:pi1} says that $\CH_v$ is simply connected for $g \geq 4$.  The
complex $\CH_v$ is a subspace of $\Cycle_v$, which is contractible
by Theorem \ref{theorem:cyclecontractible}.  We will relate the topology of $\Cycle_v$
to that of its subspace $\CH_v$ using Hatcher--Margalit's {\em height function}.
For a weighted multicurve $c_1 \gamma_1 + \cdots + c_k \gamma_k$, define\footnote{We are not assuming that the weights $c_i$
are positive, and we will later apply $\fh$ to weighted multicurves with negative weights.}
\[\fh(c_1 \gamma_1 + \cdots + c_k \gamma_k) = c_1 + \cdots + c_k.\] 
Points of $\Cycle_v$ are positively weighted multicurves, so $\fh$ gives
a map $\fh\colon \Cycle_v \rightarrow \R$.  This map is continuous; indeed,
its restriction to a cell $\Cell_v(\Gamma)$ of $\Cycle_v$ is linear.
Hatcher--Margalit observed the following:

\begin{lemma}[{\cite[\S 3]{HatcherMargalit}}]
\label{lemma:morseminimal}
Fix $g \geq 1$.  Let $v \in \HH_1(\Sigma_g)$ be primitive.  Let $\fh\colon \Cycle_v \rightarrow \R$
be the height function.  Then $\fh \geq 1$ and $\fh^{-1}(1) = \CH_v$.
\end{lemma}
\begin{proof}
Consider a vertex $\bm$ of $\Cycle_v$.  By Lemma \ref{lemma:vertices}, we can write $\bm = c_1 \gamma_1 + \cdots + c_k \gamma_k$, where
the coefficients $c_1,\ldots,c_k$ are positive integers satisfying
$v = c_1 [\gamma_1] + \cdots + c_k [\gamma_k]$.  Since the $c_i$ are positive integers, we have
\[\fh(\bm) = c_1 + \cdots + c_k \geq 1.\]
Since $\fh$ is linear on cells, this implies that $\fh \geq 1$.  To see that $\fh^{-1}(1) = \CH_v$,
note that the above inequality is an equality if and only if $k = 1$ and $c_1 = 1$, i.e., if and only if
$\bm$ is a vertex of $\CH_v$.  Since $\fh$ is linear on cells, the locus of points in a
cell where $\fh$ is $1$ is the convex hull of the vertices where $\fh$ is $1$, i.e., the vertices
of $\CH_v$ lying in the cell.  The convex hull of such vertices is a simplex of $\CH_v$.  
The lemma follows.
\end{proof}

\subsection{Horizontal cells}

A nondegenerate reduced cell $\Cell_v(\Gamma)$ is a {\em horizontal cell} of height $L$ if
$\fh(\bm) = L$ for all $\bm \in \Cell_v(\Gamma)$.  Since the restriction of $\fh$
to $\Cell_v(\Gamma)$ is linear, it is enough to check that $\fh(\bm) = L$ for all
vertices $\bm$ of $\Cell_v(\Gamma)$.

We would like to characterize this in terms of the combinatorics of $\Gamma$.  This
uses the notion of outgoing and incoming boundary components that we described
in \S \ref{section:zerosets}.  We recall it with an example:

\begin{example}
Let $\Gamma$ and $R$ be as follows:
\Figure{ExampleR}
The outgoing boundary components of $R$ are labeled by
$\partial^O_i$ and the incoming boundary components of $R$ are labeled
by $\partial^I_j$.
\end{example}

We then have the following:

\begin{lemma}
\label{lemma:characterizehorizontal}
Fix $g \geq 1$.  Let $v \in \HH_1(\Sigma_g)$ be primitive.
Let $\Gamma$ be an oriented multicurve such that $\Cell_v(\Gamma)$ is a nondegenerate
reduced cell.  Then $\Cell_v(\Gamma)$ is horizontal if and only if the following holds:
\begin{itemize}
\item[$(\spadesuit)$] For all components $R$ of $\Sigma_g$ cut open along the curves
in $\Gamma$, we have $\fh(\partial_z R) = 0$.  In other words, $R$ has the same number
of outgoing and incoming boundary components.
\end{itemize}
\end{lemma}
\begin{proof}
Since $\Cell_v(\Gamma)$ is nondegenerate, we can 
pick $\bm_{\Gamma} \in \Cell_v(\Gamma)$ such that the weight in $\bm_{\Gamma}$
of each curve in $\Gamma$ is strictly positive.
Let $p$ be the dimension of $\Cell_v(\Gamma)$.  Since $\Cell_v(\Gamma)$ is nondegenerate,
Corollary \ref{corollary:celldim} implies that there are $p+1$ components
$R_1,\ldots,R_{p+1}$ of $\Sigma_g$ cut open along the curves in $\Gamma$.
As we discussed in \S \ref{section:cellstructure}, the cell $\Cell_v(\Gamma)$ is the intersection
of $\bm_{\Gamma} + \cZ(\Gamma)$ with the nonnegative orthant.  Lemma \ref{lemma:dimzero} implies that
\[\cZ(\Gamma) = \Span{\partial_z R_1,\partial_z R_2,\ldots,\partial_z R_{p+1}}.\]
A general point of $\Cell_v(\Gamma)$ can therefore be written in the form
\[\bm_{\Gamma} + \lambda_1 (\partial_z R_1) + \cdots + \lambda_{p+1} (\partial_z R_{p+1}) \quad \text{with $\lambda_1,\ldots,\lambda_{p+1} \in \R$}.\]
The height of this point is
\[\fh(\bm_{\Gamma}) + \lambda_1 \fh(\partial_z R_1) + \cdots + \lambda_{p+1} \fh(\partial_z R_{p+1}).\]
If $(\spadesuit)$ holds, then this equals $\fh(\bm_{\Gamma})$, so $\Cell_v(\Gamma)$ is horizontal.
Conversely, assume that $\Cell_v(\Gamma)$ is horizontal.  Fixing some $1 \leq i \leq p+1$, to verify that
$(\spadesuit)$ holds we must prove that $\fh(\partial_z R_i) = 0$.  Since each curve in
$\Gamma$ appears in $\bm_{\Gamma}$ with strictly positive weight, we can find some small $\lambda>0$
such that each curve in $\bm_{\Gamma} + \lambda (\partial_z R_i)$ has strictly positive weight.
It follows that $\bm_{\Gamma} + \lambda(\partial_z R_i)$ lies in $\Cell_v(\Gamma)$, so since
$\Cell_v(\Gamma)$ is horizontal we have
\[\fh(\bm_{\Gamma}) = \fh(\bm_{\Gamma} + \lambda(\partial_z R_i)) = \fh(\bm_{\Gamma}) + \lambda \fh(\partial_z R_i).\]
Since $\lambda>0$, this implies that $\fh(\partial_z R_i)=0$, as desired.
\end{proof}

\subsection{Descending links}

Let $\Gamma$ be an oriented multicurve such that $\Cell_v(\Gamma)$ is a nondegenerate reduced
$p$-dimensional cell of $\Cycle_v$ that is horizontal of height $L$.  Our goal
is to characterize oriented multicurves $\Delta$ with $\Gamma \subset \Delta$ such that:
\begin{itemize}
\item $\Cell_v(\Delta)$ is a nondegenerate reduced $(p+1)$-dimensional cell
of $\Cycle_v$; and
\item $\fh(\bm) \leq L$ for all $\bm \in \Cell_v(\Delta)$; and
\item The only $\bm \in \Cell_v(\Delta)$ with $\fh(\bm) = L$ are points $\bm$ on
the face $\Cell_v(\Gamma)$ of $\Cell_v(\Delta)$.
\end{itemize}
We will call a cell $\Cell_v(\Delta)$ with these properties a {\em descending cell} for
$\Cell_v(\Gamma)$.

By Lemma \ref{lemma:link}, for such a descending cell $\Cell_v(\Delta)$ we have 
$\Delta = \Gamma \sqcup \Delta_0$, where $\Delta_0$ satisfies the following:
\begin{itemize}
\item[$(\dagger)$] There exists a connected component $R$ of $\Sigma_g$ cut open along the curves in $\Gamma$
such that $\Delta_0$ is a purely separating oriented multicurve on $R$.
\end{itemize}
Here we recall that an oriented multicurve $\Delta_0$ on $R$ is purely separating 
if it satisfies the following conditions:
\begin{itemize}
\item The curves in $\Delta_0$ separate $R$ into connected subsurfaces $R'$ and $R''$, but no proper
submulticurve of $\Delta_0$ separates $R$.
\item After possibly reordering $R'$ and $R''$, we have that $R'$ lies to the left of
all the curves in $\Delta_0$ and $R''$ lies to the right of all the curves in $\Delta_0$.
\end{itemize}
We call $R'$ the {\em left side} of $\Delta_0$ in $R$.  Note that the curves in $\Delta_0$ are all
outgoing boundary components of $R'$.  With this definition, we have the following:

\begin{lemma}
\label{lemma:descendingcell}
Fix $g \geq 1$.  Let $v \in \HH_1(\Sigma_g)$ be primitive.
Let $\Gamma$ be an oriented multicurve such that $\Cell_v(\Gamma)$ is a nondegenerate reduced
$p$-dimensional cell of $\Cycle_v$ that is horizontal of height $L$.  Then the oriented multicurves
$\Delta$ with $\Gamma \subset \Delta$ such that $\Cell_v(\Delta)$ is a descending
cell for $\Cell_v(\Gamma)$ are exactly those of the form $\Delta = \Gamma \sqcup \Delta_0$,
where $\Delta_0$ satisfies the following two conditions:
\begin{itemize}
\item[$(\dagger)$] There exists a connected component $R$ of $\Sigma_g$ cut open along the curves in $\Gamma$
such that $\Delta_0$ is a purely separating oriented multicurve on $R$.
\item[$(\dagger\dagger)$] Letting $R'$ be the left side of $\Delta_0$ in $R$, we have
$\fh(\partial_z R') < 0$.  In other words, $R'$ has more incoming than outgoing boundary components.
\end{itemize}
\end{lemma}
\begin{proof}
Before giving the proof, we illustrate it with an example:
\Figure{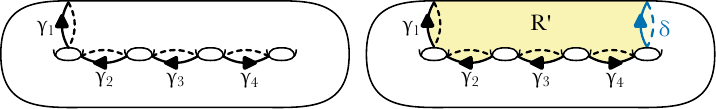}
In this example, the left-hand side shows $\Gamma$ and the right-hand side shows $\Delta$
and $R'$, and we have
\[\fh(\partial_z R') = \fh(\delta - \gamma_1 - \gamma_2 - \gamma_3 + \gamma_4) = 1-1-1-1+1=-1.\]
Letting $v = [\gamma_1] + [\gamma_2] + [\gamma_3] + [\gamma_4]$, 
the lemma we are trying to prove says that in this example the cell
$\Cell_v(\Delta)$ is a descending cell for $\Cell_v(\Gamma)$.  This cell
is parameterized by
\[t \mapsto (1-t)(\gamma_1+\gamma_2+\gamma_3) + (1+t)\gamma_4 + t \delta \quad \text{with $0 \leq t \leq 1$,}\]
and the height of the above point is $4-t$.  This decreases from $4$ to $3$ as
$t$ ranges over $0 \leq t \leq 1$.

For the general case, we know by Lemma \ref{lemma:link} that $(\dagger)$ must hold for any
descending cell.  Assume that $(\dagger)$ holds, so by Lemma \ref{lemma:link} the
cell $\Cell_v(\Delta)$ is a nondegenerate cell of $\CycleUnred_v$.  We 
must prove that $(\dagger\dagger)$ is equivalent to the cell $\Cell_v(\Delta)$ being
reduced (and hence a cell of $\Cycle_v$) and also being 
a descending cell for $\Cell_v(\Gamma)$.   

Corollary \ref{corollary:celldim} says that $\Sigma_g$ cut open
along the curves in $\Gamma$ has $p+1$ components $R_1,\ldots,R_{p+1}$.  Number them
such that $R_1 = R$.  Pick some $\bm_{\Gamma} \in \Cell_v(\Gamma)$.
As we discussed in \S \ref{section:cellstructure}, the cell $\Cell_v(\Delta)$ is the intersection
of $\bm_{\Gamma} + \cZ(\Delta)$ with the nonnegative orthant.  Lemma \ref{lemma:dimzero} implies that\footnote{Here
we are using the relation in Lemma \ref{lemma:dimzero} to eliminate the generator corresponding to
$R'' = R \setminus \Int(R')$.}
\[\cZ(\Delta) = \Span{\partial_z R',\partial_z R_2,\ldots,\partial_z R_{p+1}}.\]
Since $\Cell_v(\Gamma)$ is a horizontal cell of height $L$, we have $\fh(\bm_{\Gamma}) = L$
and $\fh(\partial_z R_i) = 0$ for $2 \leq i \leq p+1$ (see Lemma \ref{lemma:characterizehorizontal}).  
A general point of $\Cell_v(\Delta)$ that does not lie in the face $\Cell_v(\Gamma)$ can be written in the form
\[\bm_{\Gamma} + \lambda_1 (\partial_z R') + \lambda_2 (\partial_z R_2) + \cdots + \lambda_{p+1} (\partial_z R_{p+1}) \quad \text{with $\lambda_1 \neq 0$ and $\lambda_2,\ldots,\lambda_{p+1} \in \R$}.\]
Since all the curves in $\Delta_0$ appear in $\partial_z R'$ with weight $1$ and do not appear
in any of the other terms of this sum, it must be the case that $\lambda_1>0$.  The height of this
point is therefore
\begin{align*}
&\fh(\bm_{\Gamma}) + \lambda_1 \fh(\partial_z R') + \lambda_2 \fh(\partial_z R_2) + \cdots + \lambda_{p+1} \fh(\partial_z R_{p+1}) \\
=& L + \lambda_1 \fh(\partial_z R') + 0 + \cdots + 0 = L + \lambda_1 \fh(\partial_z R').
\end{align*}
This will be strictly less than $L$ if and only if $\fh(\partial_z R') < 0$, i.e., if and only if $(\dagger\dagger)$
is satisfied.  

It remains to prove that if $(\dagger\dagger)$ holds then $\Cell_v(\Delta)$ is reduced, i.e., compact.
The calculation above shows that each point of $\Cell_v(\Delta)$ has height at most $L$.  For a
point $\bu \in \Cell_v(\Delta)$ and a curve $\delta \in \Delta$, the weight of $\delta$
in $\bu$ therefore lies in the closed interval $[0,L]$.  Using the weights as coordinates, we
thus see that $\Cell_v(\Delta)$ can be identified with a closed subspace of $[0,L]^{|\Delta|}$.
This implies that $\Cell_v(\Delta)$ is compact.
\end{proof}

\subsection{Highly unbalanced curves and descending cells}
\label{section:sepdes}

We close this section by relating descending cells to the 
highly unbalanced curves we studied in \S \ref{section:sep}.
Recall that these are defined as follows.

For some $b \geq 1$, let $R$ be a compact connected oriented surface with $2b$ boundary components divided into
$b$ black components and $b$ purple components.  Recall that a highly unbalanced curve on $R$
is a simple closed essential separating curve $\delta$ satisfying the following condition:
\begin{itemize}
\item The subsurface on one side of $\delta$ has at least $2$ more boundary components of
one color than the other.
\end{itemize}
These can only exist when $b \geq 2$.
The highly unbalanced curve complex, denoted $\SepUnb(R)$, is
the full subcomplex of the curve complex spanned by the highly unbalanced curves.

To connect this to the cycle complex, fix $g \geq 1$ and let $v \in \HH_1(\Sigma_g)$
be primitive.  Let $\Gamma$ be an oriented multicurve such that $\Cell_v(\Gamma)$ is a nondegenerate reduced
$p$-dimensional cell of $\Cycle_v$ that is horizontal of height $L$.
Let $R$ be a connected component of $\Sigma_g$ cut open along the curves in $\Gamma$.
Since $\Cell_v(\Gamma)$ is horizontal, Lemma \ref{lemma:characterizehorizontal}
implies that $R$ has the same number of incoming and outgoing boundary components.
We can therefore color the incoming boundary components of $R$ black and the
outgoing boundary components of $R$ purple, as in the following:
\Figure{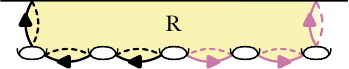}
In this setup, we will call a simple closed curve $\delta$ in $R$ a highly
unbalanced curve if it is highly unbalanced with this coloring.

Using this terminology, we then have the following:

\begin{lemma}
\label{lemma:unbalanceddescending}
Fix $g \geq 1$.  Let $v \in \HH_1(\Sigma_g)$ be primitive.
Let $\Gamma$ be an oriented multicurve such that $\Cell_v(\Gamma)$ is a nondegenerate reduced
$p$-dimensional cell of $\Cycle_v$ that is horizontal of height $L$.
Let $R$ be a connected component of $\Sigma_g$ cut open along the curves in $\Gamma$
and let $\delta$ be a highly unbalanced curve on $R$.
Then there is a unique way to orient $\delta$ such that the following holds:
\begin{itemize}
\item Set $\Delta = \Gamma \sqcup \{\delta\}$.  Then $\Cell_v(\Delta)$ is a descending cell
for $\Cell_v(\Gamma)$.
\end{itemize}
\end{lemma}
\begin{proof}
As in the following figure, orient $\delta$ such that the subsurface $R'$ of $R$ to its left
contains at least $2$ more black incoming boundary components of $R$
than purple outgoing boundary components of $R$:
\Figure{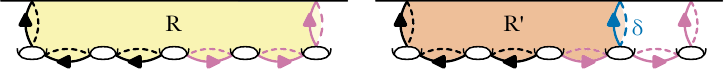}
In this figure, the left side shows $R$ and the right side shows $R'$ and $\delta$ with its orientation.
This makes $\Delta_0 = \{\delta\}$ a purely separating oriented multicurve on $R$ with left side
$R'$.  Moreover, $\delta$ is an outgoing boundary component of $R'$.  It follows
that $R'$ has more incoming than outgoing boundary components.  The lemma
now follows from Lemma \ref{lemma:descendingcell}.
\end{proof}

\section{Polyhedral disks and sublevel sets in the cycle complex}
\label{section:sublevel}

Fix $g \geq 4$.  Let $v \in \HH_1(\Sigma_g)$ be primitive.  In this section,
we rephrase Theorem \ref{maintheorem:pi1} and outline its proof.  Let
$\fh\colon \Cycle_v \rightarrow \R$ be the height function.

\subsection{Filling disks}

Theorem \ref{maintheorem:pi1} says that $\CH_v$ is simply connected for $g \geq 4$.
We will derive this from the following theorem, whose proof will occupy the rest of this paper.
A map between polyhedral complexes is {\em combinatorial} if it takes closed cells linearly and homeomorphically to closed cells.

\begin{primedtheorem}{maintheorem:pi1}
\label{maintheorem:disk}
Fix $g \geq 4$.  Let $v \in \HH_1(\Sigma_g)$ be primitive.  Let $S$ be a triangulation
of $\bbS^1$ and let $f\colon S \rightarrow \CH_v$ be an injective simplicial map.
There is then a triangulation $D$ of $\bbD^2$ with $\partial D = S$ and an extension of $f$
to a combinatorial map $F\colon D \rightarrow \CH_v$.
\end{primedtheorem}

Before discussing how we will prove this, we explain why it implies Theorem \ref{maintheorem:pi1}.

\begin{proof}[Proof of Theorem \ref{maintheorem:pi1}, assuming Theorem \ref{maintheorem:disk}]
Fix $g \geq 4$.  Let $v \in \HH_1(\Sigma_g)$ be primitive.  We must prove that
$\CH_v$ is simply connected.  Putman (\cite{PutmanTrick}; see \cite{HatcherMargalit} for an alternate proof)
proved that $\CH_v$ is connected for $g \geq 3$.  By simplicial approximation, to prove that
it is simply connected it is enough to prove that every closed edge path in $\CH_v$ is nullhomotopic.

Assume this is false, and consider a non-nullhomotopic closed edge path $\ell$ in $\CH_v$ containing
the fewest possible edges.  This minimality implies that $\ell$ does not backtrack, i.e., that it does
not traverse an edge and then go back along the same edge.  In particular, $\ell$ has at least
three edges.  We claim that minimality also implies
that $\ell$ has no self-intersections.  Indeed, assume that $\ell$ passes through the same
vertex $\gamma$ twice.  We can then divide $\ell$ into two closed edge paths based at
$\gamma$:
\Figure{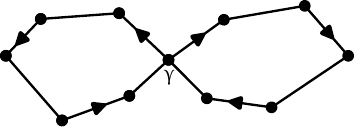}
Each of these closed edge paths based at $\gamma$ has fewer edges than $\ell$, and hence by minimality
is nullhomotopic.  This implies that $\ell$ is nullhomotopic, contradicting minimality.

For an appropriate triangulation $S$ of $\bbS^1$, there is a simplicial map
$f\colon S \rightarrow \CH_v$
parameterizing $\ell$.  Since $\ell$ has no self-intersections the map
$f$ is injective, so by Theorem \ref{maintheorem:disk} the map $f$ extends over a disk.
In particular, $f$ is nullhomotopic, a contradiction.
\end{proof}

\subsection{Filling disks in the cycle complex}

How might we prove Theorem \ref{maintheorem:disk}?
As in Theorem \ref{maintheorem:disk}, let $S$ be a triangulation
of $\bbS^1$ and let $f\colon S \rightarrow \CH_v$ be an injective simplicial map.
Since $\Cycle_v$ is contractible (Theorem \ref{theorem:cyclecontractible}) and
$\CH_v \subset \Cycle_v$, the map $f$ is nullhomotopic within
$\Cycle_v$.  The classical Lyndon--van Kampen lemma implies that $f$ extends
to a combinatorial map from a polyhedral cell complex structure on $\bbD^2$ into $\Cycle_v$.
Here is a picture of a polyhedral cell complex structure on $\bbD^2$:
\Figure{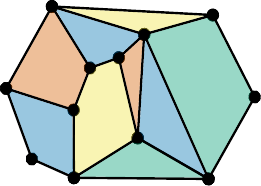}
The version of the Lyndon--van Kampen lemma we need is as follows:

\begin{lemma}[Lyndon--van Kampen Lemma]
\label{lemma:vankampen}
Let $Z$ be a polyhedral complex, let $S$ be a triangulation of $\bbS^1$, and let
$f\colon S \rightarrow Z$ be an injective combinatorial map.  Assume that $f$ is nullhomotopic.
Then there exists a polyhedral cell complex structure $D$ on $\bbD^2$ with $\partial D = S$ and an extension of $f$ to a
combinatorial map $F\colon D \rightarrow Z$.
\end{lemma}
\begin{proof}
This is a version of a classical result of van Kampen \cite{VanKampen} that was later
rediscovered by Lyndon \cite{Lyndon}.  For the version we have stated, see
\cite[Lemma 2.17]{McCammondWise}.  The statement of \cite[Lemma 2.17]{McCammondWise} differs
from our lemma in three ways:
\begin{itemize}
\item[1.] It requires $Z$ to be $2$-dimensional.  This implies the general case; indeed, just
restrict $Z$ to its $2$-skeleton.
\item[2.] It does not require $f$ to be injective, but its conclusion sometimes gives what
\cite{McCammondWise} calls a ``singular disk diagram''.  These singular disk diagrams
are ruled out by our assumption that $f$ is injective.
\item[3.] In \cite{McCammondWise}, two polyhedral cells in a disk diagram need not intersect
in a single face.  This can be fixed using the argument from the proof of \cite[Lemma 2.16]{McCammondWise}.\qedhere
\end{itemize}
\end{proof}

Applying Lemma \ref{lemma:vankampen} to the composition
\[\begin{tikzcd}
S \arrow{r}{f} & \CH_v \arrow[hook]{r} & \Cycle_v,
\end{tikzcd}\]
we get a polyhedral cell complex structure $D$ on $\bbD^2$ with $\partial D = S$ and an extension
$F\colon D \rightarrow \Cycle_v$ as in the lemma.  We will call such a map
$F\colon D \rightarrow \Cycle_v$ a {\em polyhedral filling} of $f\colon S \rightarrow \CH_v$.

\subsection{Sublevel complex}

For an integer $L \geq 1$, let $\Cycle_v[L]$ be the subcomplex of $\Cycle_v$
consisting of nondegenerate reduced cells $\Cell_v(\Gamma)$ such that $\fh(\bm) \leq L$
for all $\bm \in \Cell_v(\Gamma)$.  This is the largest subcomplex of $\Cycle_v$ that is contained
in $\fh^{-1}((-\infty,L])$.  By Lemma \ref{lemma:morseminimal}, we have
$\Cycle_v[1] = \CH_v$.
The image of our polyhedral filling $F\colon D \rightarrow \Cycle_v$
lies in $\Cycle_v[L]$ for some integer $L \geq 1$.  If $L \geq 2$, then
we will prove that $D$ and $F$ can be modified such that the image of $F$ lies in
$\Cycle_v[L-1]$.  Doing this over and over again will prove
Theorem \ref{maintheorem:disk}.

\subsection{Stratification by horizontal cells}

For an integer $d \geq 0$, define $\Cycle_v[L,d]$ to be the subcomplex of
$\Cycle_v[L]$ consisting of nondegenerate reduced cells
$\Cell_v(\Gamma)$ of height at most $L$ containing no face $\sigma$
with $\dim(\sigma) \geq d$ such that $\sigma$ is horizontal of height $L$.
Since $D$ is a $2$-dimensional polyhedral complex, the image of
our map $F\colon D \rightarrow \Cycle_v[L]$ lies
in $\Cycle_v[L,3]$.
In the remainder of the paper, we will do the following:
\begin{enumerate}
\item We will first prove that we can modify $F\colon D \rightarrow \Cycle_v[L,3]$
such that its image lies in $\Cycle_v[L,2]$, i.e., contains no horizontal $2$-cells of height $L$.  Our argument for this
can be found in \S \ref{section:horizontal2cells}. 
\item We will next prove that we can modify $F\colon D \rightarrow \Cycle_v[L,2]$ 
such that its image lies in $\Cycle_v[L,1]$, i.e., contains no horizontal $2$-cells or $1$-cells of height $L$.  Our argument
for this can be found in \S \ref{section:horizontaledges}.
\item We will finally prove that we can modify $F\colon D \rightarrow \Cycle_v[L,1]$ 
such that its image lies in $\Cycle_v[L,0] = \Cycle_v[L-1]$.  Our argument
for this can be found in \S \ref{section:vertices}.
\end{enumerate}
All these modifications might change $D$ and $F$, but will preserve $S = \partial D$ and $f = F|_S$.
We will put these three steps together and prove Theorem \ref{maintheorem:disk}
in \S \ref{section:mainproof}.

\subsection{Pushing down horizontal cells}

Before performing the above three steps, we make one final observation. 
When trying to push a disk down to get rid of horizontal cells, it is inconvenient
to have to construct combinatorial maps.  To illustrate this in an easier setting, assume
that we are mapping a $1$-dimensional complex into $\Cycle_v[L]$.  Let us focus on
eliminating a single horizontal edge of height $L$ using a $2$-dimensional descending
cell.  

The following figure shows an example of what this might look like.\footnote{This is not an actual
cell in the cycle complex, but just an illustration of the combinatorics of this situation.}  
The blue edge at the top is the horizontal
edge of height $L$.  The image of our $1$-dimensional complex is in orange, and on the right-hand
side we have pushed it into the descending cell to eliminate the horizontal edge:
\Figure{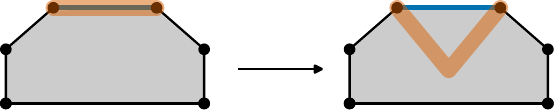}
Of course, the result is no longer a combinatorial map.
If we wanted to construct a combinatorial map in this situation, the image would have to
go all around the bottom part of the polyhedron.  Especially in higher dimensions, this
quickly becomes complicated.  The following lemma will help us avoid having to do this:  

\begin{lemma}
\label{lemma:pushdown}
Fix $g \geq 1$.  Let $v \in \HH_1(\Sigma_g)$ be primitive.  Let $L \geq 2$ and
$d \geq 1$ be integers.  Let $\Omega$ be the subspace of $\Cycle_v[L,d]$ obtained
by removing the interiors of all the $(d-1)$-dimensional cells that are horizontal
of height $L$.  Then $\Omega$ deformation retracts to $\Cycle_v[L,d-1]$.
\end{lemma}
\begin{proof}
Let $\{\sigma_i\}_{i \in I}$ be the set of $(d-1)$-dimensional cells of $\Cycle_v[L,d]$
that are horizontal of height $L$, so
\[\Omega = \Cycle_v[L,d] \setminus \bigsqcup_{i \in I} \Int(\sigma_i).\]
For each $i \in I$, pick a point $\bx_i \in \Int(\sigma_i)$.  Define a deformation retraction
$r_t\colon \Omega \rightarrow \Omega$
as follows.  

Consider a point $\bm \in \Omega$.  Let $\Cell_v(\Gamma)$
be the cell of $\Cycle_v[L,d]$ such that $\bm$ lies in the interior of $\Cell_v(\Gamma)$.
The subspace of $\Cell_v(\Gamma)$ consisting of points of height $L$ is a face of dimension at most $d-1$.
If it is empty or a face of dimension less than $d-1$, then $r_t$ fixes $\bm$.  
Otherwise, it is $\sigma_i$ for some $i \in I$.  Since $\bm \in \Omega$, we have $\bm \notin \sigma_i$.
The ray in $\Cell_v(\Gamma)$ starting at $\bx_i \in \sigma_i$
and passing through $\bm$ ends at a point $\bm'$ in the boundary of $\Cell_v(\Gamma)$.  See the following figure:
\Figure{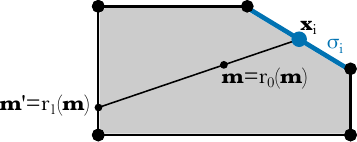}
This point $\bm'$ lies in $\Cycle_v[L,d-1]$.  Define $r_t(\bm) = (1-t)\bm + t \bm'$.
\end{proof}

\section{Move I: pushing down horizontal \texorpdfstring{$2$}{2}-cells}
\label{section:horizontal2cells}

We now begin the program outlined in \S \ref{section:sublevel}.
Our first result is as follows:

\begin{lemma}
\label{lemma:pushhorizontal2cells}
Fix $g \geq 4$.  Let $v \in \HH_1(\Sigma_g)$ be primitive.  Let $S$ be a triangulation
of $\bbS^1$ and let $f\colon S \rightarrow \CH_v$ be an injective simplicial map.
For some integer $L \geq 2$, let $F\colon D \rightarrow \Cycle_v$ 
be a polyhedral filling of $f$ whose image lies in $\Cycle_v[L,3]$.
There then exists a polyhedral filling $F'\colon D' \rightarrow \Cycle_v$ of $f$ whose image lies in $\Cycle_v[L,2]$.
\end{lemma}
\begin{proof}
Let $\Omega$ be the subspace of $\Cycle_v[L,3]$ obtained
by removing the interiors of all the $2$-dimensional cells that are horizontal
of height $L$.  Below we will construct
a continuous map $G\colon D \rightarrow \Omega$ with $G|_{\partial D} = f$.  
This will imply the lemma.  Indeed, since $\Omega$ deformation
retracts to $\Cycle_v[L,2]$ (Lemma \ref{lemma:pushdown}), we can homotope $G$ without
changing $G|_{\partial D} = f$ to a map whose image lies in $\Cycle_v[L,2]$.
This will imply that $f\colon S \rightarrow \CH_v$ is nullhomotopic within
$\Cycle_v[L,2]$, so by Lemma \ref{lemma:vankampen} (the Lyndon--van Kampen Lemma)
there exists a polyhedral filling $F'\colon D' \rightarrow \Cycle_v$ of $f$ whose image lies in $\Cycle_v[L,2]$.

It remains to construct a continuous map $G\colon D \rightarrow \Omega$ with $G|_{\partial D} = f$.
Let $\fS$ be the set of $2$-cells $\sigma$ of $D$ such that $F(\sigma)$ is a
horizontal $2$-cell of height $L$.  The map $F$
takes $D \setminus \cup_{\sigma \in \fS} \Int(\sigma)$ into $\Omega$, and
$G$ will equal $F$ on $D \setminus \cup_{\sigma \in \fS} \Int(\sigma)$.
Fixing some $\sigma \in \fS$, to extend $G$ over $\sigma$ we must
construct a map $G\colon \sigma \rightarrow \Omega$ with $G|_{\partial \sigma} = F|_{\partial \sigma}$.

Write $F(\sigma) = \Cell_v(\Gamma)$, so $\Cell_v(\Gamma)$ is a horizontal $2$-cell of height $L$.
By Corollary \ref{corollary:celldim},
the curves in $\Gamma$ separate $\Sigma_g$ into three subsurfaces $R_1$ and $R_2$ and $R_3$.
Since $\Cell_v(\Gamma)$ is a horizontal cell, Lemma \ref{lemma:characterizehorizontal} says
that each $R_i$ has the same number of outgoing and incoming boundary components.

If some $R_i$ has exactly one outgoing and one incoming boundary component, then
the curves in $\Gamma$ corresponding to those boundary components are homologous.
From this, we see that if each $R_i$ has exactly one outgoing and one incoming boundary component,
then all the curves in $\Gamma$ are homologous.  There are three such curves $\gamma_1$ and $\gamma_2$
and $\gamma_3$.  Let $w \in \HH_1(\Sigma_g)$ be their common homology class.
Since $\Cell_v(\Gamma)$ is nondegenerate, it contains a point
$\lambda_1 \gamma_1 + \lambda_2 \gamma_2 + \lambda_3 \gamma_3$ with $\lambda_1,\lambda_2,\lambda_3 > 0$.
By definition, we have
\begin{align*}
v &= \lambda_1 [\gamma_1] + \lambda_2 [\gamma_2] + \lambda_3 [\gamma_3]
  = (\lambda_1+\lambda_2+\lambda_3) w = L w,
\end{align*}
where the final equality follows from the fact that $\Cell_v(\Gamma)$ is horizontal of height $L$.  Since $L \geq 2$,
this contradicts the fact that $v$ is primitive.

We deduce that some $R_i$ has at least $2$ outgoing boundary components and at least $2$ incoming boundary components.  Reordering
the $R_i$, we can assume this holds for $R_1$.  Recall that we defined highly unbalanced curves in \S \ref{section:sep} and
\S \ref{section:sepdes}.  As in the following figure, we can find a highly unbalanced simple
closed curve $\delta$ in $R_1$:
\Figure{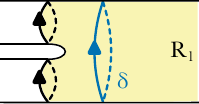}
By Lemma \ref{lemma:unbalanceddescending}, we can orient $\delta$ such that
$\Cell_v(\Gamma \sqcup \{\delta\})$ is a descending cell for $\Cell_v(\Gamma)$.  In fact, we have oriented $\delta$ in this way in the above
figure.  Set $\Delta = \Gamma \sqcup \{\delta\}$.
The interior of $\Cell_v(\Delta)$ lies in $\Omega$.

Pick a point $\bm_0$ in $\Int(\Cell_v(\Delta)) \subset \Omega$. 
Subdivide $\sigma$ by adding a vertex $c_0$:
\Figure{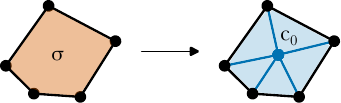}
Let $G\colon \sigma \rightarrow \Cycle_v$ equal $F$ on $\partial \sigma$.
Set $G(c_0) = \bm_0$, and extend $G$ linearly over each triangle of our subdivision.
Here is a schematic illustration of this one dimension lower:
\Figure{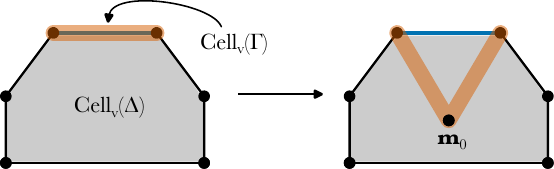}
The map $G$ takes $\sigma$ into $\Omega$, as desired.
\end{proof}

\section{Move II: pushing down horizontal \texorpdfstring{$1$}{1}-cells}
\label{section:horizontaledges}

We continue with the program discussed in \S \ref{section:sublevel}.  Our second result is as follows:

\begin{lemma}
\label{lemma:pushhorizontal1cells}
Fix $g \geq 4$.  Let $v \in \HH_1(\Sigma_g)$ be primitive.  Let $S$ be a triangulation
of $\bbS^1$ and let $f\colon S \rightarrow \CH_v$ be an injective simplicial map.
For some integer $L \geq 2$, let $F\colon D \rightarrow \Cycle_v$
be a polyhedral filling of $f$ whose image lies in $\Cycle_v[L,2]$.
There then exists a polyhedral filling $F'\colon D' \rightarrow \Cycle_v$ of $f$ whose image lies in $\Cycle_v[L,1]$.
\end{lemma}
\begin{proof}
Let $\Omega$ be the subspace of $\Cycle_v[L,2]$ obtained
by removing the interiors of all the $1$-dimensional cells that are horizontal
of height $L$.  Lemma \ref{lemma:pushdown} says that $\Omega$ deformation 
retracts to $\Cycle_v[L,1]$.  Just like in the proof of Lemma \ref{lemma:pushhorizontal2cells},
it is enough to construct a continuous map
$G\colon D \rightarrow \Omega$ with $G|_{\partial D} = f$.

Let $\fE$ be the set of edges $e$ of $D$ such that $F(e)$ is a horizontal $1$-cell of height $L$.
Since $L \geq 2$ and $F$ takes the boundary of $D$ to the height-$1$ locus $\CH_v$, each $e \in \fE$ is an interior edge of $D$.
Each $e \in \fE$ is a face of two $2$-cells that we will call its {\em neighbors}.  
Since the image of $F$ has no horizontal $2$-cells of height $L$, the two neighbors of $e \in \fE$
are mapped by $F$ to descending $2$-cells for $F(e)$.  In particular, all their vertices other than the
endpoints of $e$ have height strictly less than $L$.  Consequently, 
no $2$-cell of $D$ can be a neighbor to two different edges in $\fE$.
Here is an illustration of what this can look like:
\Figure{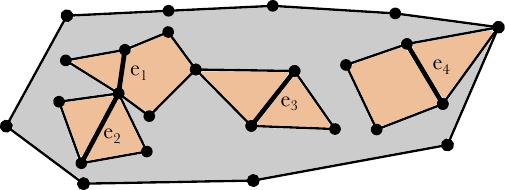}
This figure only shows elements $e_i \in \fE$ (in black) and their neighbors (in orange).  The remaining cells
of $D$ lie in the grey region.  
For $e \in \fE$, let $N(e)$ be the subcomplex of $D$ formed by the two neighbors of $e$.
The map $F$ takes $D \setminus \cup_{e \in \fE} \Int(N(e))$ into $\Omega$, and
$G$ will equal $F$ on $D \setminus \cup_{e \in \fE} \Int(N(e))$.
Fixing some $e \in \fE$, to extend $G$ over $N(e)$ we must
construct a map $G\colon N(e) \rightarrow \Omega$ with $G|_{\partial N(e)} = F|_{\partial N(e)}$.
To simplify our notation, set $N = N(e)$.

Write $F(e) = \Cell_v(\Gamma)$ for some nondegenerate reduced oriented multicurve $\Gamma$ on
$\Sigma_g$.  By assumption, $\Cell_v(\Gamma)$ is a $1$-dimensional horizontal cell
of height $L \geq 2$.  By Corollary \ref{corollary:celldim}, the multicurve $\Gamma$ divides
$\Sigma_g$ into two subsurfaces $R_1$ and $R_2$.  

Let $h_i$ be the genus of $R_i$.  Lemma \ref{lemma:characterizehorizontal}
says that the subsurface $R_i$ has the same number $b_i \geq 1$ of incoming and outgoing boundary
components.  Using the fact that $L \geq 2$, the same argument we gave in Lemma \ref{lemma:pushhorizontal2cells}
shows that it is not possible for $b_1 = b_2 = 1$.  Reordering the $R_i$, we can assume that $b_1 \leq b_2$.
The picture looks like this:
\Figure{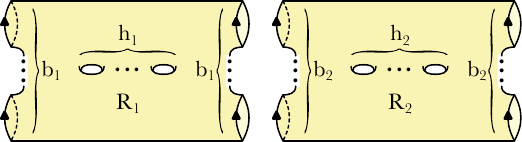}
In this picture, 
the indicated boundary components are glued together in pairs to form $\Sigma_g$.  Some connect $R_1$ to $R_2$,
and others may connect an $R_i$ to itself.  

Let $B$ and $B'$ be the two $2$-cells of $N$.  Both $F(B)$ and $F(B')$
are descending cells for $F(e) = \Cell_v(\Gamma)$.
By Lemma \ref{lemma:descendingcell},
we can write $F(B) = \Cell_v(\Gamma \sqcup \Delta_0)$ and
$F(B') =  \Cell_v(\Gamma \sqcup \Delta'_0)$,
where $\Delta_0$ and $\Delta'_0$ are each purely
separating oriented multicurves in one of the $R_i$ satisfying a condition on incoming
and outgoing boundary components we will recall later.  The oriented multicurves
$\Delta_0$ and $\Delta'_0$ might live in different $R_i$.

Recall that our goal is to define $G\colon N \rightarrow \Omega$ with $G|_{\partial N} = F|_{\partial N}$:
\Figure{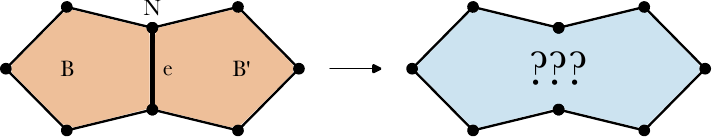}
We divide the proof of this into two cases:

\begin{case}{1}
\label{case:horizontal1cell.1}
We can define $G\colon N \rightarrow \Omega$ with $G|_{\partial N} = F|_{\partial N}$ if either of the following holds:
\begin{itemize}
\item[(i)] We have $b_1 \geq 2$, so since $b_1 \leq b_2$ we also have $b_2 \geq 2$.
\item[(ii)] We have $b_1 = 1$, but either $h_2 \geq 1$ or $b_2 \geq 3$.  
Note that since we cannot have $b_1 = b_2 = 1$, if $b_1=1$ then necessarily $b_2 \geq 2$.
It follows that $h_2+b_2 \geq 3$.
\end{itemize}
For later use, note that both (i) and (ii) only depend on $F(e)$, not $F(B)$ or $F(B')$.
\end{case}

Recall that we defined highly unbalanced curves in \S \ref{section:sep} and \S \ref{section:sepdes}.
Let $\SepUnb(R_i)$ be the complex of highly unbalanced curves on $R_i$.
The complex $\SepUnb(R_i)$ is empty if $b_i = 1$.  However, it is nonempty if $b_i \geq 2$.
See the following figure:
\Figure{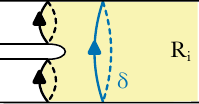}
For a highly unbalanced curve $\delta$ on $R_i$, Lemma \ref{lemma:unbalanceddescending} says
that we can orient $\delta$ such that
the cell $\Cell_v(\Gamma \cup \{\delta\})$ is a descending cell
for $\Cell_v(\Gamma)$.  In fact, we have oriented $\delta$ in this way in the above
figure.  We will always orient such curves $\delta$ in this way.
For each highly unbalanced curve $\delta$ on $R_i$, pick a point $\bm(\delta)$ in 
$\Int(\Cell_v(\Gamma \sqcup \{\delta\})) \subset \Omega$.

Let $X$ be the join $\SepUnb(R_1) \ast \SepUnb(R_2)$.  We claim that $X$ is connected.  Indeed,
there are two cases:
\begin{itemize}
\item In situation (i) from Case \ref{case:horizontal1cell.1}, we have $b_1,b_2 \geq 2$.  This
implies that $\SepUnb(R_1)$ and $\SepUnb(R_2)$ are both nonempty, so their join is connected.
\item In situation (ii) from Case \ref{case:horizontal1cell.1}, since $b_1 = 1$ we have
$\SepUnb(R_1) = \emptyset$.  It follows that $X = \SepUnb(R_2)$.  Since $h_2 + b_2 \geq 3$,
Lemma \ref{lemma:sepunbconnected} says that $\SepUnb(R_2)$ is connected.  
\end{itemize}
If $\delta$ and $\delta'$ are distinct vertices of $X$ that are joined by an edge, then $\delta$
and $\delta'$ are disjoint.  It follows that $\Gamma \cup \{\delta,\delta'\}$ is an oriented multicurve.
Since $\Cell_v(\Gamma \cup \{\delta\})$ and $\Cell_v(\Gamma \cup \{\delta'\})$ are
descending cells for $\Cell_v(\Gamma)$, it follows that $\Cell_v(\Gamma \cup \{\delta,\delta'\})$
satisfies the following:
\begin{itemize}
\item It is a nondegenerate cell all of whose points have height at most $L$.
\item Its only points of height $L$ are the points of $\Cell_v(\Gamma)$.  In particular,
its interior lies in $\Omega$.
\end{itemize}
The line segment connecting $\bm(\delta)$ and $\bm(\delta')$ lies in this cell and does not intersect
$\Cell_v(\Gamma)$, so this line segment lies in $\Omega$.  These line segments interact with $e$ and $N$
in the following way.  Consider the following partial triangulation of $N$ with
two interior vertices $x$ and $x'$:
\Figure{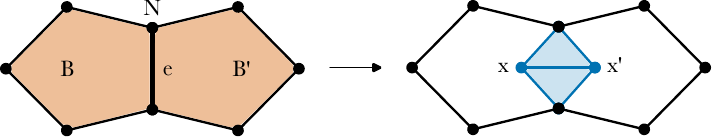}
We can map this into $\Omega$ by mapping the boundary $\partial N$ via $F$, taking $x$ and $x'$ to $\bm(\delta)$ and $\bm(\delta')$, and
then extending linearly on both triangles.  We will use these building blocks to fill in the entire interior of $N$
and define $G\colon N \rightarrow \Omega$ with $G|_{\partial N} = F|_{\partial N}$.

Recall that just before Case \ref{case:horizontal1cell.1} started we introduced
the multicurves $\Delta_0$ and $\Delta'_0$.  Each is a purely separating oriented
multicurve in some $R_i$, and $F(B) = \Cell_v(\Gamma \sqcup \Delta_0)$
and $F(B')=\Cell_v(\Gamma \sqcup \Delta'_0)$ are descending cells for $F(e)=\Cell_v(\Gamma)$.
If $\Delta_0$ lies in $R_i$ and $R'_i$ is the subsurface of $R_i$ to its left,
then Lemma \ref{lemma:descendingcell} implies that $R'_i$ has more incoming than
outgoing boundary components.  As in the following figure, let $\eta$ be an oriented simple
closed separating curve in $R_i$ that is disjoint from $\Delta_0$, to the right of
$\Delta_0$, and together with $\Delta_0$ cobounds a genus-$0$ subsurface:
\Figure{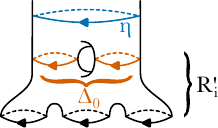}
As in this figure, we orient $\eta$ such that $\Delta_0$ is to its left.
Since $R'_i$ has more incoming than outgoing boundary components, it follows that
$\eta$ is a highly unbalanced curve in $R_i$, i.e., a vertex of $X$.  Note that if $\Delta_0$
consists of a single curve then that curve is isotopic to $\eta$.
In a similar way, we can find a vertex $\eta'$ of $X$ that is disjoint from $\Delta'_0$.

Since $X$ is connected, we can find a sequence of vertices
$\eta = \eta_1,\ldots,\eta_k = \eta'$
of $X$ forming an edge path in $X$.  Take $N$, and replace its two polyhedral cells $B$ and $B'$ with the
following triangulation with $k$ interior vertices $x_1,\ldots,x_k$:
\Figure{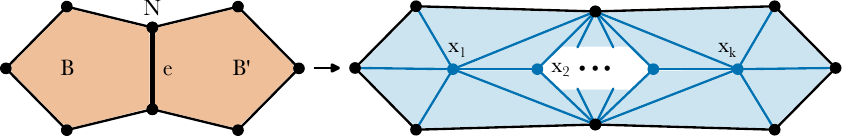}
Since $\eta$ is disjoint from $\Delta_0$ and $\eta'$ is disjoint from $\Delta'_0$, we can
define $G\colon N \rightarrow \Omega$ by setting $G|_{\partial N} = F|_{\partial N}$,
letting $G(x_i) = \bm(\eta_i)$ for $1 \leq i \leq k$, and then extending $G$ linearly
over each triangle.
This completes the proof in this case. 

\begin{case}{2}
We can define $G\colon N \rightarrow \Omega$ with $G|_{\partial N} = F|_{\partial N}$ if $b_1 = 1$ and $h_2 = 0$ and $b_2 = 2$.
\end{case}

We will actually do something slightly different: we will find a $2$-dimensional polyhedral complex $N'$
with $N' \cong \bbD^2$ and $\partial N' = \partial N$ together with a continuous map
$G\colon N' \rightarrow \Omega$ such that $G|_{\partial N'} = F|_{\partial N}$.  Since $N$ and $N'$
are homeomorphic and have the same boundary, this is enough to prove the desired result.

Our assumptions imply that $\Gamma = \{\gamma,\gamma',\eta\}$, where the curves in $\Gamma$
and the $R_i$ look like the following:
\Figure{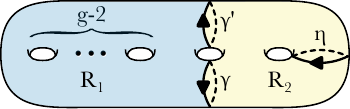}
Set $\oe = F(e) = \Cell_v(\Gamma)$.  Since $\oe$ is a nondegenerate
$1$-cell of $\Cycle_v$, we can write $v \in \HH_1(\Sigma_g)$ as a positive
linear combination of the homology classes of the curves in $\Gamma$.
Since $[\gamma] = [\gamma']$ and the vertices of $\Cycle_v$ are positive
integer linear combinations of curves (Lemma \ref{lemma:vertices}),
there exist integers $c,d>0$ such that the vertices of
$\oe$ are $c \gamma+d\eta$ and $c\gamma'+d\eta$.  Since $\oe$ is
horizontal of height $L$, we have $c+d = L$.

For some $i=1,2$, the multicurve $\Delta_0$ is a purely separating oriented
multicurve in $R_i$ such that $F(B)=\Cell_v(\Gamma \sqcup \Delta_0)$
is a descending cell for $F(e)=\Cell_v(\Gamma)$.  Letting $R'_i$ be the subsurface
of $R_i$ to the left of $\Delta_0$, 
Lemma \ref{lemma:descendingcell} implies that $R'_i$ has more incoming than
outgoing boundary components.  For this to hold, $\Delta_0$ must consist of a single
oriented curve in $R_2$.
Similarly, recalling that $F(B') = \Cell_v(\Gamma \sqcup \Delta'_0)$, we have that
$\Delta'_0$ consists of a single oriented curve in $R_2$.  We remark that
$F(B)$ and $F(B')$ must either both be triangles or both be quadrilaterals, but we will not need this.

Let $\gamma''$ be the following oriented curve:
\Figure{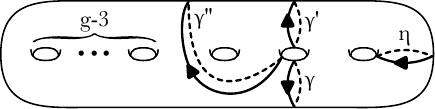}
We have $[\gamma''] = [\gamma] = [\gamma']$, so we also have a vertex
$c \gamma'' + d \eta$ of $\Cycle_v$.  This fits into a $2$-dimensional triangular cell 
$\otau = \Cell_v(\Gamma \sqcup \{\gamma''\})$ in $\Cycle_v$ with one edge equal to $\oe$ as follows:
\Figure{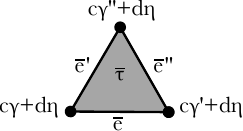}
Let $\oe'$ and $\oe''$ be  the other two labeled edges.
The cell $\otau$ is horizontal of height $L$.
Since $g \geq 4$, we have $g-3 \geq 1$.  This implies the following key property of $\oe'$ and $\oe''$:
\begin{itemize}
\item[$(\varheartsuit)$] The curves making up $\oe' = \Cell_v(\{\gamma,\gamma'',\eta\})$ and $\oe'' = \Cell_v(\{\gamma',\gamma'',\eta\})$ both separate $\Sigma_g$ into two surfaces of positive genus.
\end{itemize}
Since $\Delta_0$ lies in $R_2$, we have a $3$-dimensional cell 
$\oZ = \Cell_v(\Gamma \sqcup \Delta_0 \sqcup \{\gamma''\})$.  Both 
$\otau$ and $F(B) = \Cell_v(\Gamma \sqcup \Delta_0)$ are $2$-dimensional
faces of $\oZ$, and $\oZ$ is a descending cell for the horizontal $2$-cell $\otau$.
There are multiple possibilities for what $\oZ$ might look like.  Here are two:
\Figure{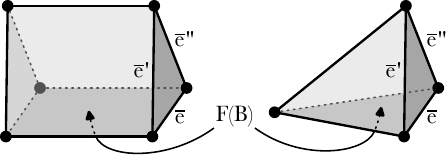}
Similarly, we have a $3$-dimensional cell $\oZprime = \Cell_v(\Gamma \sqcup \Delta'_0 \sqcup \{\gamma''\})$
with both $\otau$ and $F(B') = \Cell_v(\Gamma \sqcup \Delta'_0)$ as faces, and $\oZprime$
is a descending cell for $\otau$.

Let $Z$ and $Z'$ be abstract polyhedral complexes with faces $B$ and $B'$ equipped
with isomorphisms $\phi\colon Z \rightarrow \oZ$ and $\phi' \colon Z' \rightarrow \oZprime$
extending the isomorphisms $F|_B\colon B \rightarrow F(B)$ and $F|_{B'}\colon B' \rightarrow F(B')$.
Let $\tau$ and $e$ and $e'$ and $e''$ be the faces of $Z$ and $Z'$ mapping to
the corresponding faces of $\oZ$ and $\oZprime$.  Let $W$ be the polyhedral complex
obtained by gluing $Z$ and $Z'$ together along their common face $\tau$.  
For instance, $W$ might look like the following:
\Figure{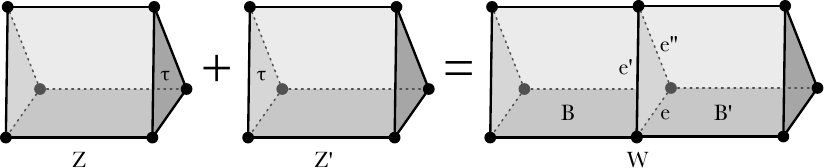}
As in this figure, $W$ contains $B$ and $B'$, which we recall are joined along their common edge $e$
to form $N$.  The map $F|_N\colon N \rightarrow \Cycle_v$ we are studying extends to a map
$\Phi\colon W \rightarrow \Cycle_v$ restricting to $\phi$ and $\phi'$ on $Z$ and $Z'$.

We have $W \cong \bbD^3$, so $\partial W = \bbS^2$.  Let $N'$ be the result of deleting the
interior of $N \cong \bbD^2$ from $\partial W$, so $N'$ is a polyhedral complex that is homeomorphic
to $\bbD^2$ such that $\partial N' = \partial N$.  It looks like the following:
\Figure{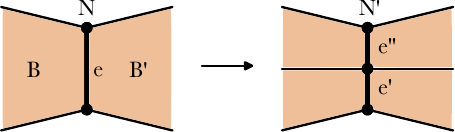}
The structures of $N$ and $N'$ away from the indicated portions take multiple forms, though
we always have $\partial N' = \partial N$.

Let $G'\colon N' \rightarrow \Cycle_v$ be the restriction of $\Phi$ to $N'$, so
$G'|_{\partial N'} = F|_{\partial N}$.  The only points of $N'$ that are taken to 
height-$L$ points of $\Cycle_v$ are the points of $e'$ and $e''$, both of which go to horizontal edges
of height $L$.  Since $N'$ has more edges mapping to horizontal edges of height $L$
than $N$, it might seem like we have made negative progress.  However, by
$(\varheartsuit)$ above we can apply the argument from Case \ref{case:horizontal1cell.1} to
both $e'$ and $e''$.  Doing this lets us find a map $G\colon N' \rightarrow \Omega$
with $G|_{\partial N'} = F|_{\partial N}$, as desired.
\end{proof}

\section{Move III: pushing vertices down}
\label{section:vertices}

Our final result in the program discussed in \S \ref{section:sublevel} is as follows.
We will combine our results to prove our main theorem in the next section (\S \ref{section:mainproof}).

\begin{lemma}
\label{lemma:pushhorizontal0cells}
Fix $g \geq 4$.  Let $v \in \HH_1(\Sigma_g)$ be primitive.  Let $S$ be a triangulation
of $\bbS^1$ and let $f\colon S \rightarrow \CH_v$ be an injective simplicial map.
For some integer $L \geq 2$, let $F\colon D \rightarrow \Cycle_v$
be a polyhedral filling of $f$ whose image lies in $\Cycle_v[L,1]$.
There then exists a polyhedral filling $F'\colon D' \rightarrow \Cycle_v$ of $f$ whose image lies in 
$\Cycle_v[L,0] = \Cycle_v[L-1]$.
\end{lemma}
\begin{proof}
Let $\Omega$ be the subspace of $\Cycle_v[L,1]$ obtained
by removing all the vertices of height $L$.
Lemma \ref{lemma:pushdown} says that $\Omega$ deformation
retracts to $\Cycle_v[L,0]$.  Just like in the proof of Lemma \ref{lemma:pushhorizontal2cells},
it is enough to construct a continuous map
$G\colon D \rightarrow \Omega$ with $G|_{\partial D} = f$.

Let $\fV$ be the set of vertices $x$ of $D$ such that $F(x)$ has height $L$.
Since $L \geq 2$ and $F$ takes the boundary of $D$ to the height-$1$ locus $\CH_v$, 
each $x \in \fV$ is an interior vertex of $D$.
For $x \in \fV$, let $N(x) \cong \bbD^2$ be the subcomplex of $D$ consisting of the cells
containing $x$ together with all their faces.
Since the image of $F$ has no horizontal $2$-cells or $1$-cells of height $L$, each point
of $N(x)$ other than $x$ maps to a point of height less than $L$.
Consequently, for distinct $x,y \in \fV$ the interiors of $N(x) \cong \bbD^2$ and
$N(y) \cong \bbD^2$ are disjoint.
Here is an illustration of what this can look like:
\Figure{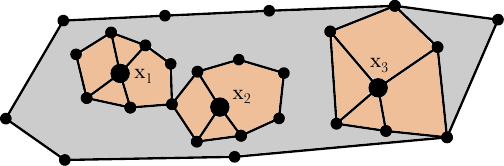}
The map $F$ takes $D \setminus \cup_{x \in \fV} \Int(N(x))$ into $\Omega$, and
$G$ will equal $F$ on $D \setminus \cup_{x \in \fV} \Int(N(x))$.
Fixing some $x \in \fV$, to extend $G$ over $N(x)$ we must
construct a map $G\colon N(x) \rightarrow \Omega$ with $G|_{\partial N(x)} = F|_{\partial N(x)}$.
To simplify our notation, set $N = N(x)$.

Write $F(x) = \Cell_v(\Gamma)$ for some nondegenerate reduced oriented multicurve $\Gamma$ on
$\Sigma_g$.  By assumption, $\Cell_v(\Gamma)$ is a $0$-dimensional cell
of height $L \geq 2$.  By Corollary \ref{corollary:celldim}, the multicurve $\Gamma$ does
not separate $\Sigma_g$.  Let $b = |\Gamma|$.  Since $F(x)$ has height $L \geq 2$, we
have $b \geq 2$.  Let $R$ be the surface obtained by cutting $\Sigma_g$ open
along $\Gamma$.  The surface $R$ is a genus-$(g-b)$ surface with $b$ incoming boundary components
and $b$ outgoing boundary components:
\Figure{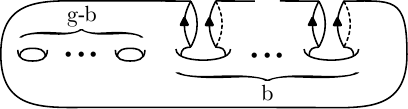} 
Let $\SepUnb(R)$ be the complex of highly unbalanced curves on $R$ (see \S \ref{section:sep}
and \S \ref{section:sepdes}).
For a highly unbalanced curve $\delta$ on $R$, Lemma \ref{lemma:unbalanceddescending} says
that we can orient $\delta$ such that
the cell $\Cell_v(\Gamma \cup \{\delta\})$ is a descending cell
for $\Cell_v(\Gamma)$.  We will always orient such curves $\delta$ in this way.

For each highly unbalanced curve $\delta$ on $R$, pick a point $\bm(\delta)$ in
$\Int(\Cell_v(\Gamma \sqcup \{\delta\})) \subset \Omega$.  For a $p$-simplex
$\Delta = \{\delta_0,\ldots,\delta_p\}$ in $\SepUnb(R)$, the points
$\bm(\delta_i)$ all lie in a cell $\Cell_v(\Gamma \sqcup \Delta)$,
so the convex hull of the $\bm(\delta_i)$ forms a simplex in the cycle complex.
Since each $\bm(\delta_i)$ has height less than $L$, this simplex lies in $\Omega$.
We can therefore define a map $\Phi\colon \SepUnb(R) \rightarrow \Omega$
by letting $\Phi(\delta)= \bm(\delta)$ for a vertex $\delta$ and extending
linearly over simplices.

Since $(g-b)+b = g \geq 4$, Lemma \ref{lemma:sepunb1connected}
says that $\SepUnb(R)$ is simply connected.  Recall that our goal is
to construct a map $G\colon N \rightarrow \Omega$ such that $G|_{\partial N} = F|_{\partial N}$.
We have $N \cong \bbD^2$ and $\partial N \cong \bbS^1$.  Since $\SepUnb(R)$ is
simply connected, to construct $G$ it is enough to prove that
$F|_{\partial N}\colon \partial N \rightarrow \Omega$ is homotopic 
through maps $\partial N \rightarrow \Omega$ to the image under $\Phi$ of a closed edge path
in $\SepUnb(R)$.  

Some of the vertices of $\partial N$ are adjacent to the central
vertex $x$ of $N$.  Enumerate these in clockwise order around $x$ as $y_1,\ldots,y_{n+1}$, where $y_{n+1} = y_1$.
Throughout the rest of this proof, subscripts should be interpreted modulo $n$.  For $1 \leq i \leq n$, let
$e_i$ be the edge of $N$ connecting $x$ and $y_i$:
\Figure{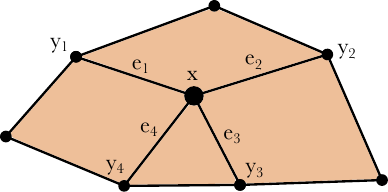}
The map $F$ takes $e_i$ to a descending edge for $F(x) = \Cell_v(\Gamma)$.  By Lemma \ref{lemma:descendingcell}, we
can write $F(e_i) = \Cell_v(\Gamma \sqcup \Delta_i)$, where $\Delta_i$ is a purely separating
multicurve on $R$ such that the subsurface $R'_i$ of $R$ to its left has more
incoming than outgoing boundary components.  Note that the components of $\Delta_i$ are
all outgoing boundary components of $R'_i$.  Let $R''_i$ be the subsurface of $R$ to the right of $\Delta_i$.

The following two claims are the key to the proof:

\begin{claim}{1}
\label{claim:pushvertex.1}
For all $1 \leq i \leq n$, there exists a highly unbalanced curve $\zeta_i$ on $R$ that
is disjoint from $\Delta_i$ and $\Delta_{i+1}$.
\end{claim}
\begin{proof}[Proof of claim]
Let $B$ be the $2$-cell of $N$ containing $e_i$ and $e_{i+1}$.  Since $F(B)$ contains
$F(e_i) = \Cell_v(\Gamma \sqcup \Delta_i)$ as a codimension-$1$ face, Lemma \ref{lemma:link}
implies that $F(B) = \Cell_v(\Gamma \sqcup \Delta_i \sqcup \Lambda)$, where $\Lambda$
is a purely separating multicurve in either $R'_i$ or $R''_i$.  Since $F(B)$ also
contains $F(e_{i+1}) = \Cell_v(\Gamma \sqcup \Delta_{i+1})$ as a codimension-$1$ face,
we have $\Delta_{i+1} \subset \Delta_i \sqcup \Lambda$.  In other words, each component
of $\Delta_{i+1}$ that does not lie in $\Delta_i$ lies in $\Lambda$.  If
$\Lambda \subset R''_i$, then we can find a $\zeta_i$ as in the claim in $R'_i$ as follows:
\Figure{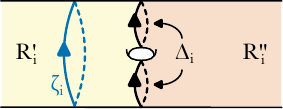}
We remark that if $\Delta_i$ has a single component then $\Delta_i = \{\zeta_i\}$.
The case where $\Lambda$ lies in $R'_i$ is similar.
\end{proof}

\begin{claim}{2}
\label{claim:pushvertex.2}
For all $1 \leq i \leq n$, there exists an edge path $\rho_i$ in $\SepUnb(R)$ from $\zeta_{i-1}$ to
$\zeta_i$ consisting of highly unbalanced curves that are disjoint from $\Delta_i$.
\end{claim}
\begin{proof}[Proof of claim]
If $\zeta_{i-1}=\zeta_i$, then we can take the constant path.  Assume,
therefore, that $\zeta_{i-1} \neq \zeta_i$.  If $\zeta_{i-1}$ is disjoint from $\zeta_{i}$, then we can take $\rho_i$ to be the edge connecting
$\zeta_{i-1}$ and $\zeta_{i}$.  Otherwise, it must be the case that $\zeta_{i-1} \cup \zeta_{i}$ lies
in either $R'_i$ or $R''_i$.  Just like in the proof of Claim \ref{claim:pushvertex.1}, we can
find a highly unbalanced curve $\eta$ lying in the subsurface $R'_i$ or $R''_i$ that does
not contain $\zeta_{i-1} \cup \zeta_{i}$.  We can then take $\rho_i$ to be the path going from
$\zeta_{i-1}$ to $\eta$ to $\zeta_{i}$.
\end{proof}

Recall that our goal is to prove that
$F|_{\partial N}\colon \partial N \rightarrow \Omega$ is homotopic
through maps $\partial N \rightarrow \Omega$ to the image under $\Phi$ of a closed edge path
in $\SepUnb(R)$.  Also, recall that for a vertex $\delta$ of $\SepUnb(R)$ we have
$\Phi(\delta) = \bm(\delta) \in \Omega$.  Using the notation from Claims \ref{claim:pushvertex.1} and \ref{claim:pushvertex.2},
the map $F|_{\partial N}\colon \partial N \rightarrow \Omega$ is homotopic
to the image under $\Phi$ of the closed edge path
\[\begin{tikzcd}
\zeta_1 \arrow[no head]{r}{\rho_2} & \zeta_2 \arrow[no head]{r}{\rho_3} & \cdots \arrow[no head]{r}{\rho_n} & \zeta_n \arrow[no head]{r}{\rho_1} & \zeta_1.
\end{tikzcd}\]
The homotopy is depicted here:
\Figure{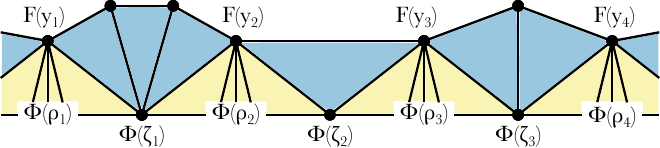}
The blue region of the homotopy comes from Claim~\ref{claim:pushvertex.1}, and the yellow
region from Claim~\ref{claim:pushvertex.2}.
\end{proof}

\section{Proof of the main theorem}
\label{section:mainproof}

In \S \ref{section:sublevel}, we deduced Theorem \ref{maintheorem:pi1} from Theorem \ref{maintheorem:disk}. 
We now complete the program outlined in \S \ref{section:sublevel} by proving Theorem \ref{maintheorem:disk}, whose statement we recall.

\begin{restatetheorem}{maintheorem:disk}
Fix $g \geq 4$.  Let $v \in \HH_1(\Sigma_g)$ be primitive.  Let $S$ be a triangulation
of $\bbS^1$ and let $f\colon S \rightarrow \CH_v$ be an injective simplicial map.
There is then a triangulation $D$ of $\bbD^2$ with $\partial D = S$ and an extension of $f$
to a combinatorial map $F\colon D \rightarrow \CH_v$.
\end{restatetheorem}
\begin{proof}
Since $\Cycle_v$ is contractible (Theorem \ref{theorem:cyclecontractible}) and contains
$\CH_v$ as a subcomplex (cf.\ \S \ref{section:embedcv}), the composition
\[\begin{tikzcd}
S \arrow{r}{f} & \CH_v \arrow[hook]{r} & \Cycle_v
\end{tikzcd}\]
is nullhomotopic.  Lemma \ref{lemma:vankampen} (the Lyndon--van Kampen Lemma) implies that
there exists a polyhedral cell complex structure $D$ on $\bbD^2$ with $\partial D = S$ and an
extension of $f$ to a combinatorial map $F\colon D \rightarrow \Cycle_v$.  

The image
of $F$ lies in $\Cycle_v[L]$ for some integer $L \geq 1$.  In fact, since $D$ is $2$-dimensional the
image of $F$ lies in $\Cycle_v[L,3]$. 
If $L \geq 2$, then by combining Lemmas \ref{lemma:pushhorizontal2cells} and \ref{lemma:pushhorizontal1cells} and 
\ref{lemma:pushhorizontal0cells}, we
can modify $D$ and $F$ to get a new $D$ and $F$ with $F(D) \subset \Cycle_v[L-1]$.  Repeating this
over and over again, we get a $D$ and $F$ with $F(D) \subset \Cycle_v[1]$.  

Lemma \ref{lemma:morseminimal} says
that $\Cycle_v[1] = \CH_v$, so we have produced a polyhedral cell complex structure $D$ on $\bbD^2$ with $\partial D = S$ and an
extension of $f$ to a combinatorial map $F\colon D \rightarrow \CH_v$.  Since $\CH_v$ is a simplicial complex
and $F\colon D \rightarrow \CH_v$ is a combinatorial map, the polyhedral complex $D$ must be a triangulation of $\bbD^2$.  The theorem
follows.
\end{proof}

\section{AI declaration and the history of this paper}
\label{section:ai}

In this section, I discuss the history of this paper and the role that AI played in it.
As in the rest of this paper, fix $g \geq 1$ and let $v \in \HH_1(\Sigma_g)$ be primitive.

\subsection{History of main theorem}

I figured out how to prove Theorem \ref{maintheorem:pi1} in the spring of 2014 while teaching a graduate topics
class on the Torelli group.  In that class, I taught Hatcher--Margalit's proof from \cite{HatcherMargalit} that
the Torelli group is generated by separating twists and bounding pair maps.  This uses their proof that
$\CH_v$ is connected for $g \geq 3$, and thus rests on the fact that $\Cycle_v$ is contractible.  My notes
\cite{PutmanCycle} on the contractibility of $\Cycle_v$ were prepared for this course.

I did not write up my proof of Theorem \ref{maintheorem:pi1} for two reasons.  First, it felt
a little preliminary since it was clear that it should generalize to give higher connectivity.
I assumed that either I or one of my PhD students
would return to this problem at some point and find a more complete result.
Second, at the time
I did not know any potential applications of it.

\subsection{Homology of Torelli}

The work of Minahan \cite{MinahanThesis},
Minahan--Putman \cite{MinahanPutmanH2}, and Gaifullin \cite{GaifullinBig} on the homology groups
of the Torelli group is such an application.  My work with Minahan in \cite{MinahanPutmanH2}
depended on Minahan's paper \cite{MinahanAcyclic} claiming that $\CH_v$ is $(g-3)$-acyclic.  In fact,
we only needed that it is $1$-acyclic for $g \geq 4$.  When we wrote \cite{MinahanPutmanH2}, I did
not understand \cite{MinahanAcyclic}.  Since I already knew how to prove that $\CH_v$ is
$1$-connected for $g \geq 4$, I did not worry too much about whether \cite{MinahanAcyclic} was correct.
Once I learned that it had errors, I started writing this paper.

\subsection{Writing}

Every word in this paper was written by me.
I wrote it the same way I wrote all my previous papers: using {\tt vim} in a terminal window
on my Mac.  The figures were drawn in Inkscape. 
After I finished writing this paper, I used an LLM to proofread it.
I went through it section by section, repeatedly prompting the LLM to find typos and errors.
During this process, I addressed the LLM's suggestions using my own words and
was careful to not introduce any LLM-generated text into the paper. 

\subsection{LLM experimentation}

Partway through the writing process, I decided to experiment to see whether an LLM could
prove the main result of this paper.  On Nov.\ 29, 2026, I asked the Pro version of one
of the LLMs to do the following:\footnote{This is the exact prompt I used, though in the chat
window the LaTeX was not rendered.}
\begin{quote}
Fix some $g \geq 4$.  Let $\Sigma_g$ be a closed orientable genus $g$ surface and let
$v \in \HH_1(\Sigma_g)$ be primitive.  Let $X$ be the full subcomplex of the curve complex of $\Sigma_g$
whose vertices are simple closed curves that with some choice of orientation are homologous to $v$.
Prove that $X$ is $1$-connected.  One possible approach would be to generalize the proof from
Hatcher-Margalit's paper ``Generating the Torelli group'' that this complex is connected for $g \geq 3$.
Be warned that Minahan's paper ``The acyclicity of the complex of homologous curves'' has errors, so
do not rely on it.
\end{quote}
After thinking for about an hour, it gave up and said it could not prove this.  It correctly pointed
out that the main obstacle to generalizing Hatcher--Margalit was dealing with horizontal edges.  I
then gave it a sequence of hints based upon the approach I took in this paper.  After an extensive back-and-forth, it
produced a document that it claimed had a proof.  I did not look very carefully at this document.  However,
given the hints I gave the LLM, I expect that its proposed proof is correct.

After the above experiment, I made several attempts to get the LLM to generalize the argument 
in its document to prove higher connectivity.  It was not able to do this,
and pointed out a variety of obstacles preventing such a generalization.  At this point, I gave up
and continued writing this paper.

\begin{remark}
As I discussed in the introduction, Gaifullin \cite{GaifullinMinahan} has independently proved
that $\CH_v$ is $(g-3)$-connected.  As he emphasizes in his paper, his proof can be viewed
as a correction and simplification of Minahan's approach.
\end{remark}

\end{document}